\documentclass[reqno,11pt]{amsart}
\usepackage{relsize}
\usepackage{scalerel}
\usepackage[margin=1in]{geometry}
\usepackage{stackengine,wasysym}
\usepackage{todonotes}
\usepackage{xcolor}
\usepackage{mathrsfs}
\usepackage{dsfont}
\usepackage{mathtools}
\usepackage[hyperfootnotes=false,colorlinks=true,linkcolor = blue, urlcolor  = blue, citecolor = blue]{hyperref}
\usepackage[sort,nocompress]{cite}
\usepackage{float}
\usepackage{amsmath, amsthm, amssymb,amsfonts}
\usepackage{times}
\usepackage{color}
\usepackage{comment}
\usepackage[toc,page]{appendix}
\usepackage{verbatim}
\usepackage{enumerate}
\usepackage{aliascnt}

\newcommand{\pa}{\partial}

\newcommand{\fr}{\frac}
\newcommand{\na}{\nabla}
\newcommand{\be}{\begin{equation}}
\newcommand{\ee}{\end{equation}}
\newcommand{\ba}{\begin{array}{l}}
\newcommand{\ea}{\end{array}}

\newcommand{\supp}{\operatorname{supp}}

\usepackage{MnSymbol,wasysym}

\def\ZZ{{\mathbb Z}}
\def\RR{{\mathbb R}}
\def\TT{{\mathbb T}}

\def\PP{\mathbb P}
\def\H{\mathcal H}

\def\B{\mathcal B}

\theoremstyle{plain}

\numberwithin{equation}{section}

\newtheorem{theorem}{Theorem}[section]
\newaliascnt{proposition}{theorem}
\newtheorem{proposition}[proposition]{Proposition}
\aliascntresetthe{proposition}
\newaliascnt{lemma}{theorem}
\newtheorem{lemma}[lemma]{Lemma}
\aliascntresetthe{lemma}
\newaliascnt{corollary}{theorem}
\newtheorem{corollary}[corollary]{Corollary}
\aliascntresetthe{corollary}
\newaliascnt{remark}{theorem}

\aliascntresetthe{remark}
\newaliascnt{definition}{theorem}

\aliascntresetthe{definition}

\newif\ifshowrevisions
\showrevisionsfalse
\definecolor{revAddColor}{rgb}{0,0.55,0}
\definecolor{revDelColor}{rgb}{0.85,0,0}
\definecolor{revChgColor}{rgb}{0.55,0,0.75}
\definecolor{revNoteColor}{rgb}{0.95,0.45,0}
\ifshowrevisions
  
  \newcommand{\revdel}[1]{{\color{revDelColor}#1}}

  \newcommand{\revnote}[1]{{\color{revNoteColor}\textsf{[#1]}}}
\else
  
  \newcommand{\revdel}[1]{}

  \newcommand{\revnote}[1]{}
\fi

\title{Global Regularity for Electroconvection in Porous Media}

\usepackage{cleveref}

\begin{document}

\author{Elie Abdo}
\address{Department of Mathematics, American University of Beirut, Beirut 1107-2020, Lebanon}
\email{ea94@aub.edu.lb}

\author{Peter Constantin}
\address{Department of Mathematics, Princeton University, Princeton, NJ 08544, USA}
\email{const@math.princeton.edu}

\author{Mihaela Ignatova}
\address{Department of Mathematics, Temple University, Philadelphia, PA 19122, USA}
\email{ignatova@temple.edu}

\author{Quyuan Lin}
\address{School of Mathematical and Statistical Sciences, Clemson University, Clemson, SC 29634, USA}
\email{quyuanl@clemson.edu}

\author{Quoc-Hung Nguyen}
\address{State Key Laboratory of Mathematical Sciences, Academy of Mathematics and Systems Science,
Chinese Academy of Sciences, Beijing 100190, China; Institute of Mathematics, Academy
of Mathematics and Systems Science, the Chinese Academy of Sciences, Beijing 100190, China}
\email{qhnguyen@amss.ac.cn}

\date{\today}

\begin{abstract}
We consider the critical Darcy electroconvection equation on the two-dimensional torus, with velocity $u = -\PP(qRq)$ and dissipation $\Lambda = (-\Delta)^{\frac{1}{2}}$. We prove global regularity for arbitrary zero-mean $C^1$ initial data, without any smallness assumption on the amplitude. The argument is based on a symmetrized dyadic kernel decomposition of the quadratic constitutive law. We construct an invariant modulus of continuity in two stages. We first show that a logarithmic modulus of continuity cannot cease to control the charge density increments, and then, using it, we construct an invariant  H\"{o}lder modulus of continuity, adapted to the quadratic nonlocal nonlinearity. We improve lower bounds on the dissipation of finite differences at a putative saturation point of the modulus of continuity, and use a key bound on the velocity increment at such a point, controlled by the dissipation and a finite set of frequencies, terminating at the scale where the contact occurs.   We also prove the upgrade from H\"{o}lder continuity to smooth behavior.

\end{abstract}


\maketitle

\section{Introduction} \label{sec:intro}

\subsection{Electroconvection in porous media and the main result} \label{sec:intro-model}

Electroconvection describes the motion of a fluid driven by electric forces that act on charges carried by the fluid itself. Electric forces move the fluid, and the flow redistributes the charge. A well studied physical setting is that of a thin liquid crystal film suspended in an annulus, across which a voltage is applied. Experiments and numerical simulations in this setting display the onset of convection, the formation of vortex patterns, and turbulent charge density transport \cite{DDDM, TDM, TDDM}. In such films, the charge density is confined to a two-dimensional region, whereas the electric field that it generates lives in the surrounding three-dimensional space. This dimensional contrast is the source of the nonlocal operators that appear in the models. When the fluid is viscous, the charge density equation is coupled to the Navier--Stokes equations. Global smoothness for a two-dimensional model of this type was proved in \cite{CEIV}, and its long time behavior was studied on the torus in \cite{AI-dynamics} and in bounded domains in \cite{AI-bounded}.

In this paper, we consider electroconvection in a porous medium. When a fluid flows through the pores of a solid matrix, the dominant dissipation mechanism is not the internal friction of the fluid, but the friction with the pores. The balance of forces is then described by Darcy's law \cite{Bear}, in which the Stokes operator is replaced by a damping term. Charged fluids and liquid crystals confined in porous structures arise in electrokinetic transport, in electrochemical and microfluidic devices, and in experiments on liquid crystals in random porous media \cite{GAW}. In the mathematical literature, ionic diffusion coupled to Darcy flow was studied in \cite{IS}, and electroconvection in porous media under an imposed transverse magnetic field was studied in \cite{ACIL}.

We briefly recall how the model arises \cite{AI}. Let $q$ be the charge density of a fluid occupying a planar region. The electric potential generated by $q$ in the surrounding three-dimensional space restricts to the plane as  $\Phi = \Lambda^{-1} q$, where $\Lambda = (-\Delta)^{\frac{1}{2}}$ is the square root of the two-dimensional Laplacian, and where all physical constants are set equal to one. Consequently, the electric field in the plane is $E = -\nabla \Phi = -Rq$, where $R = \nabla \Lambda^{-1}$ is the vector of Riesz transforms, and the electric force acting on the fluid is $F = qE = -qRq$. We consider a fluid that equilibrates rapidly and flows at low Reynolds number, so that the electric force is balanced by the Darcy damping,
\be \label{eq:intro-darcy}
u + \nabla p = -qRq, \qquad \nabla \cdot u = 0.
\ee
This gives $u = -\PP(qRq)$, where $\PP$ is the Leray projection onto divergence-free vector fields. The charge density is carried by the fluid and is conducted by the electric field according to Ohm's law, so that the current is $qu + E$. Since $\nabla \cdot u = 0$ and $\nabla \cdot E = -\Delta \Lambda^{-1} q = \Lambda q$, the conservation of charge yields the active scalar equation
\be \label{eq:main}
\pa_t q + u \cdot \nabla q + \Lambda q = 0, \qquad u = -\PP(qRq), \qquad \int_{\TT^2} q(x, t) dx = 0,
\ee
which we consider on the two-dimensional torus $\TT^2 = (\RR/2\pi\ZZ)^2$. 

The equation \eqref{eq:main} has two basic a priori bounds. Since $u$ is divergence-free, the energy identity
\be \label{eq:intro-energy}
\frac{1}{2} \frac{d}{dt} \|q\|_{L^2}^2 + \|\Lambda^{\frac{1}{2}} q\|_{L^2}^2 = 0
\ee
holds, and the pointwise inequality of \cite{CC} gives the maximum principle $\|q(t)\|_{L^{\infty}} \le \|q_0\|_{L^{\infty}}$. Moreover, since $\PP$ and $R$ are homogeneous of degree zero, the equation posed on $\RR^2$ is invariant under the scaling $q(x, t) \mapsto q(\lambda x, \lambda t)$, which leaves the $L^{\infty}$ norm unchanged. Thus \eqref{eq:main} is critical with respect to its strongest coercive a priori bound, exactly as the critical surface quasi-geostrophic (SQG) equation. In SQG, however, the velocity depends linearly on the scalar, whereas here it depends quadratically on the charge, through two nonlocal operators, neither of which is bounded on $L^{\infty}$.

For the equation \eqref{eq:main} posed on $\RR^2$, global weak solutions were constructed in \cite{AI}, and local well-posedness for strong solutions was proved there. Global existence and Gevrey regularity were also obtained in \cite{AI} when the initial data are sufficiently small in critical Besov spaces. For arbitrary data, it was shown there that a H\"older bound on the charge is sufficient for smoothness, and, with subcritical dissipation $\Lambda^{\gamma}$, $\gamma \in (1, 2]$, global smoothness was obtained without a smallness assumption. In the presence of a transverse magnetic field, global weak solutions for bounded initial charge were constructed in \cite{ACIL}. For sufficiently strong fields, global regularity was proved there for small initial charge satisfying an additional $H^3$ bound, and, as the field strength tends to infinity, inviscid and critical dissipative SQG limits were obtained on different time scales. The problem of global regularity for arbitrary smooth data in the critical case, without a magnetic field, remained open. In this paper, we solve this problem.

\begin{theorem}[Global regularity for arbitrary $C^1$ data]
\label{thm:main}
Let $q_0\in C^1(\TT^2)$ be real-valued with zero mean, and
set $Q=\|q_0\|_{L^\infty}$. Then \eqref{eq:main}, with initial condition $q(\cdot,0)=q_0$, has a unique global solution
\begin{equation*}
q\in C([0,\infty);C^1(\TT^2))
\cap C^\infty(\TT^2\times(0,\infty))
\end{equation*}
satisfying, for every integer $m\ge0$,
\be \label{eq:main-holder}
\sup_{t\ge0}e^{t/2}t^m[q(t)]_{C^{m+\alpha}}\le C_m.
\ee
Here $\alpha\in(0,1)$ is arbitrary, and $C_m$ depends only on $m$, $\alpha$, $Q$, and $\|\nabla q_0\|_{L^\infty}$.
\end{theorem}

The solution also satisfies
\be \label{eq:main-Linfty}
\int_{\TT^2}q(x,t)\,dx=0,
\qquad \|q(t)\|_{L^\infty}\le Q,
\qquad t\ge0.
\ee
For $m\ge1$, the weighted quantity in \eqref{eq:main-holder} is extended by zero at $t=0$.

\subsection{Comparison with SQG and related equations} \label{sec:intro-sqg}

The critical SQG equation
\be \label{eq:intro-sqg}
\pa_t \theta + R^{\perp} \theta \cdot \nabla \theta + \Lambda \theta = 0
\ee
arises in geophysical fluid dynamics \cite{HPGS} and was proposed as a two-dimensional model for the three-dimensional Euler equations \cite{CMT}. It shares with \eqref{eq:main} the scaling, the maximum principle, and the $L^{\infty}$ criticality. The global regularity of critical SQG was established independently in \cite{KNV} and in \cite{CafV}, and other proofs were given in \cite{KN, CV}. These methods were extended to active scalars with general linear constitutive laws and to slightly supercritical dissipation \cite{Kis, DKSV}, and they led to H\"older bounds and long time results for forced critical SQG \cite{CTV}. A H\"older bound is sufficient for smoothness \cite{CW}. In the incompressible porous medium equation \cite{CGO, CCGO}, Darcy's law is forced by gravity, and the velocity is again a linear operator of order zero applied to the density. In all of these works, the linearity of the constitutive law is used in an essential way. We explain below why none of the three main approaches to critical SQG applies directly to \eqref{eq:main}.
The De Giorgi approach of \cite{CafV} treats \eqref{eq:intro-sqg} as a linear drift-diffusion equation with a divergence-free drift bounded in $L^{\infty}(0, \infty; BMO)$. For SQG, this bound follows from the maximum principle and the boundedness of the Riesz transforms from $L^{\infty}$ to $BMO$. For \eqref{eq:main}, the maximum principle gives $Rq \in BMO$, but the velocity is the Leray projection of the product $qRq$, and the a priori information available at the level of $\|q\|_{L^{\infty}}$ is that $u$ belongs to $L^p$ for all $p < \infty$, with norms that grow polynomially in $p$. A uniform $BMO$ bound for the drift is not available. Moreover, drift-diffusion equations with divergence-free drifts that are merely supercritical may lose continuity \cite{SVZ}, so that any argument has to use the specific structure of the velocity.

The approach of \cite{KNV} shows that a suitable modulus of continuity $\omega$ cannot be violated for the first time. If $\theta$ obeys $\omega$, then $R^{\perp}\theta$ obeys the modulus
\be \label{eq:intro-Omega}
\Omega(\xi) = A \left(\int_0^{\xi} \frac{\omega(\eta)}{\eta} d\eta + \xi \int_{\xi}^{\infty} \frac{\omega(\eta)}{\eta^2} d\eta\right),
\ee
which depends linearly on $\omega$, and at a breakthrough point the transport contribution $\omega'(\xi)\Omega(\xi)$ is compared with a dissipative contribution. An unbounded modulus with a carefully balanced slow growth at large distances, together with the scaling $\omega(B\xi)$, accommodates arbitrary smooth data. For \eqref{eq:main}, the velocity increment is quadratic in the charge density. At an increment $h$, it involves the product of $\omega(|h|)$ with the Riesz transform of the charge at scales larger than $|h|$, and the latter is of size
\be \label{eq:intro-log}
\int_{|h|}^{1} \frac{\omega(\eta)}{\eta} d\eta \le 4Q \log \frac{1}{|h|}
\ee
for a modulus bounded by $4Q$. Compared with SQG, the quadratic constitutive law introduces an
additional factor of the charge into the transport term.
Thus, enlarging the modulus by a constant factor worsens the
balance between transport and dissipation, while the critical
scaling leaves the amplitude $Q$ unchanged. A successful direct estimate using a power-law modulus for example would necessitate a smallness condition on $Q$.
Explicitely, for example for the modulus
$\omega(\rho)=4Q\min\{1,(\rho/\ell)^\alpha\}$, where
$0<\ell<1$ and $0<\alpha<1$.
For $0<\rho<\ell$, we have
$\rho\omega'(\rho)=\alpha\omega(\rho)$ and
\[
\int_\rho^1 \frac{\omega(\eta)}{\eta}\,d\eta
=
\frac{4Q}{\alpha}
\left[1-\left(\frac{\rho}{\ell}\right)^\alpha\right]
+4Q\log\frac1\ell.
\]
The coefficient that must be small at a contact point is therefore
\be \label{eq:intro-holder-fail}
\rho \omega'(\rho) \left(Q + \int_{\rho}^{1} \frac{\omega(\eta)}{\eta} d\eta\right).
\ee
At $\rho=\ell\,2^{-1/\alpha}$, this coefficient is at least $4Q^2$.
Thus decreasing $\alpha$ does not make it small uniformly over
the contact scale $\rho$. This direct estimate using the power
modulus therefore imposes a smallness condition on $Q$.

The approach of \cite{CV, CTV} is based on nonlinear lower bounds for the dissipation of finite differences. For SQG, the velocity increment $\delta_h u = R^{\perp} \delta_h \theta$, where $\delta_h f(x) = f(x + h) - f(x)$, is a linear function of the increment alone, and its contributions from small scales are controlled by the dissipation of $\delta_h \theta$. For \eqref{eq:main}, we write $u = \B(q, q)$ with the symmetric bilinear operator $\B(a, b) = -\frac{1}{2}\PP(aRb + bRa)$, and we obtain the identity
\be \label{eq:intro-increment}
\delta_h u = 2\B\left(\frac{q(\cdot + h) + q}{2}, \delta_h q\right).
\ee
One input is the increment. The other input is the semi-sum, an averaged charge density, and this has the full amplitude of the solution and its Riesz transform is not bounded in $L^{\infty}$. In addition, two inputs at comparable high frequencies may produce an output at a much lower frequency. For each pair of input frequencies of size $2^j$, the output spreads over $j$ dyadic blocks, and a block-by-block estimate grows linearly in $j$.

The main challenges arise from:
\begin{enumerate}
\item The quadratic and doubly nonlocal constitutive law $u = -\PP(qRq)$. Neither $\PP$ nor $R$ is bounded on $L^{\infty}$, and the drift is not controlled in $BMO$ by the maximum principle.
\item The bilinear structure \eqref{eq:intro-increment} of the velocity increment, in which one input has the full amplitude of the solution and carries no smallness at small scales.
\item The absence of a small parameter. The amplitude cannot be removed by scaling, and a direct H\"older argument leads to  a large contribution from the velocity increment.
\end{enumerate}

\subsection{Main ideas and new approach} \label{sec:intro-ideas}

Our proof is a nonlocal maximum principle for a modulus of continuity of the charge density. Its core is a velocity estimate at a hypothetical point where the modulus would be attained, which is adapted to the quadratic law and in which the dangerous part of the constitutive law enters only through dyadic blocks of the charge density below the contact frequency. We describe the four main ingredients.

\smallskip\noindent
{\bf{(1) A symmetrized dyadic kernel decomposition.}} The two factors of $qRq$ cannot be estimated separately, since the Riesz transform of a low-frequency truncation of a bounded function is not bounded uniformly in the truncation. We therefore work with the symmetric form $\B(a,b) = -\fr{1}{2}\PP(aRb+bRa)$, whose symbol is
\be \label{eq:intro-symbol}
\mathfrak{m}(\xi, \eta) = -\frac{i}{2} P_{\xi + \eta}\left(\frac{\xi}{|\xi|} + \frac{\eta}{|\eta|}\right), \qquad P_n = I - \frac{n \otimes n}{|n|^2}.
\ee
The symmetrization produces a cancellation: the symbol vanishes on the antidiagonal $\eta = -\xi$. For dyadic blocks $\Delta_j a$ and $\Delta_k b$, we split $\B(\Delta_j a, \Delta_k b)$ into a regular part $\mathcal{R}_{jk}$, whose output frequency is comparable to the larger input frequency, and a high-high-to-low part $\mathcal{H}_{jk}$, in which comparable input frequencies $|j - k| \le 4$ produce output frequencies below $2^{j - 5}$. The kernel of the regular part obeys the product bound
\be \label{eq:intro-regular}
|K^{\mathcal{R}}_{jk}(y, z)| \le C \Phi_j(y) \Phi_k(z),
\ee
where $\Phi_j$ are positive averaging kernels concentrated at the spatial scale $2^{-j}$. Thus the regular part can be localized at the natural scale of either input. \\
For the kernel of the high-high-low interaction, in  Proposition \ref{bilinearprop} we prove 
\be \label{eq:intro-hhl}
|K^{i}_{jk}(y, z)| \le C 2^{i - j} \Phi_j(y - z) \Phi_i(z), \qquad 0 \le i \le j - 6.
\ee
and consequently
\be 
\|\B(\Delta_j a, \Delta_k b)\|_{L^{\infty}} \le C\|\Delta_j a\|_{L^{\infty}} \|\Delta_k b\|_{L^{\infty}}
\ee uniformly in $j$ and $k$, and the pointwise bound 
\be
|\mathcal{H}_{jk}(\Delta_j a, \Delta_k g)(x)| \le C 2^{-j/2} \|\Delta_j a\|_{L^{\infty}} \sqrt{D[g](x)},
\ee 
where $D[g](x)$ is the finite-difference dissipation of $g$ at $x$ defined in \eqref{eq:D-identity}. The odd-multiplier cancellation behind this construction is related to the symmetrized Riesz products and bilinear anti-divergence forms used in \cite{BSV, IM}. The construction is carried out in Section \ref{sec:dyadic}.
\smallskip\noindent

{\bf{(2) Control of the semi-sum averaged charge density at a point where the  modulus is saturated.}} The dissipation controls local averages of dyadic blocks: for $0 \le m \le k$,
\be \label{eq:intro-local}
(\Phi_m * |\Delta_k g|)(x) \le C \int_{\TT^2} \Phi_m(z) |g(x - z) - g(x)| dz \le C 2^{-\frac{m}{2}} \sqrt{D[g](x)}.
\ee
Applied to $g = \delta_h q$, this controls the high-frequency blocks of the increment in \eqref{eq:intro-increment}. The new point is that, at a point where the modulus is attained, the semi-sum averaged charge density is controlled as well. Suppose that $q$ obeys a concave modulus $\omega$ and that $\delta_h q(x) = \omega(|h|)$. Then, for all $z$,
\be \label{eq:intro-average}
\left|\frac{q(x + z + h) + q(x + z)}{2} - \frac{q(x + h) + q(x)}{2}\right| \le \frac{1}{2}\left(\omega(|h|) - \delta_h q(x + z)\right) + \omega'(|h|) |z|.
\ee
Thus the local variation of the averaged charge is controlled
by the deficit of the increment from its maximal value, together
with the linear term $\omega'(|h|)|z|$.
After averaging at scale $2^{-j}$, these two terms are bounded by
$C2^{-j/2}\sqrt{D[\delta_hq](x)}$ and
$C2^{-j}\omega'(|h|)$, respectively. This control uses the saturation of the modulus, and not an $L^{\infty}$ bound for $Rq$, which is not available.  Combining \eqref{eq:intro-local}, \eqref{eq:intro-average}, and the kernel bounds \eqref{eq:intro-regular} and \eqref{eq:intro-hhl}, we localize the increment when it carries the higher frequency, the averaged charge when it carries the higher frequency, and the increment in the high-high-to-low interactions. The low-low interactions are treated by the mean value theorem. In Proposition \ref{velocitycontact}, we prove that if $|\delta_h q(x)| = \omega(|h|)$ and $2^{-J-1} < |h| \le 2^{-J}$, then
\be \label{eq:intro-velocity}
|\delta_h u(x)| \le C \left(\|q\|_{L^{\infty}} + \sum\limits_{j = -1}^{J} \|\Delta_j q\|_{L^{\infty}} \right) \left(\omega(|h|) + \sqrt{|h| D[\delta_h q](x)} \right).
\ee
Only the frequencies below the contact frequency $2^J$ enter the first factor. Since $\|\Delta_j q\|_{L^{\infty}} \le C\omega(2^{-j})$, this factor is a dyadic version of the integral in \eqref{eq:intro-log}. In comparison with \eqref{eq:intro-Omega}, the contributions from scales smaller than $|h|$ are absorbed by the dissipation through the term $\sqrt{|h| D[\delta_h q](x)}$, and the contributions from larger scales appear as a multiplicative prefactor, which is the only place where the unboundedness of $R$ on $L^{\infty}$ enters.

\smallskip\noindent
{\bf{(3) A first-contact criterion.}} At the same point where the modulus is attained, we prove the lower bound $D[\delta_h q](x) \ge c\, \omega(|h|)^2/|h|$, in the spirit of the nonlinear maximum principles of \cite{CV}. The lower bounds of \cite{CV} are expressed in terms of the $L^{\infty}$ norm of the solution. Here we use instead a growth condition on the modulus, and the resulting bound does not involve the amplitude of the charge, which is large. At a first time where $|\delta_h q|^2/\omega(|h|)^2$ reaches the value $1$, the transport term is bounded by $2\omega'(|h|)\omega(|h|)|\delta_h u(x)|$, and \eqref{eq:intro-velocity} and the lower bound for the dissipation show that it is absorbed by the dissipation provided that
\be \label{eq:intro-criterion}
\rho\, \omega'(\rho) \left(\|q_0\|_{L^{\infty}} + \sum\limits_{j = -1}^{J_{\rho}} \|\Delta_j q(t)\|_{L^{\infty}} \right) \le \varepsilon_0, \qquad 2^{-J_{\rho} - 1} < \rho \le 2^{-J_{\rho}},
\ee
for all times and all $\rho$ below a fixed length, where $\varepsilon_0$ is an absolute constant (Proposition \ref{firstcontactprop}). The condition \eqref{eq:intro-criterion} is the precise form of the prefactor \eqref{eq:intro-holder-fail}.

\smallskip\noindent
{\bf{(4) A two-stage propagation of moduli.}} The coefficient in \eqref{eq:intro-criterion} is made small in two stages, and this is how we overcome the absence of a small parameter. First, for a small length $\ell$ and $a = 4 + \log(\sqrt{2}\pi/\ell)$, we preserve the logarithmic modulus
\be \label{eq:intro-omegalog}
\omega_{\log}(\rho) = 4\|q_0\|_{L^{\infty}} \left(\frac{a}{a + \log(\ell/\rho)}\right)^{\beta}, \quad 0 < \rho \le \ell,
\ee
continued by $4\|q_0\|_{L^{\infty}}$ for $\rho \ge \ell$. For this modulus,
\be \label{eq:intro-logratio}
\frac{\rho\, \omega_{\log}'(\rho)}{\omega_{\log}(\rho)} = \frac{\beta}{4 + \log(\sqrt{2}\pi/\rho)},
\ee
and the logarithmic factor cancels exactly the logarithmic growth of the truncated sum, which, by the maximum principle alone, is at most $CQ(1 + J_{\rho}) \le CQ \log(\sqrt{2}\pi/\rho)$. The coefficient in \eqref{eq:intro-criterion} is then bounded by $C\beta Q^2$, and the choice $\beta = b_*/(1 + Q^2)$ preserves $\omega_{\log}$ for arbitrary amplitude (Theorem \ref{logtheorem}). The preserved modulus implies the dyadic decay $\|\Delta_j q(t)\|_{L^{\infty}} \le CQa^{\beta}(1 + j)^{-\beta}$, and hence the improved bound
\be \label{eq:intro-truncated}
\|q_0\|_{L^{\infty}} + \sum\limits_{j = -1}^{J} \|\Delta_j q(t)\|_{L^{\infty}} \le C\|q_0\|_{L^{\infty}} a^{\beta} (1 + J)^{1 - \beta},
\ee
which is sublinear in $J$, uniformly in time. This is crucially used in the next stage when we show that the H\"{o}lder  modulus $4\|q_0\|_{L^{\infty}} \min\left\{1, (\rho/\ell)^{\alpha}\right\}$ is invariant in time. We choose the exponent $\alpha$ after  $\beta$ was fixed. Inserting \eqref{eq:intro-truncated} into \eqref{eq:intro-criterion}, we bound the coefficient by $C\|q_0\|_{L^{\infty}}^2 (\alpha a)^{\beta}$, which tends to zero with $\alpha$ (Theorem \ref{holdertheorem}). In particular, the truncated frequency sum in \eqref{eq:intro-velocity} is never estimated by means of the H\"older exponent that is being propagated. This breaks the circularity that would make the prefactor \eqref{eq:intro-holder-fail} coefficient large.

The amplitude decays exponentially (Corollary \ref{cor:exponential-holder}). The weighted estimates in Appendix \ref{app:weighted-holder}, combined with the $C^1$ bound near $t=0$ and interpolation, give global continuation and \eqref{eq:main-holder} for every fixed $\alpha\in(0,1)$.

\subsection{Organization of the paper} \label{sec:intro-organization}

This paper is organized as follows. In Section \ref{sec:prelim}, we fix notation, we recall the kernel representation of $\Lambda$ and the dissipation $D[f]$, we introduce the Littlewood--Paley decomposition on $\TT^2$ and the averaging kernels $\Phi_j$, and we recall the local theory and the maximum principle for \eqref{eq:main}. In Section \ref{sec:dyadic}, we construct the symmetrized dyadic kernel decomposition of the constitutive law and prove the kernel bounds for the regular and high-high-to-low parts (Proposition \ref{bilinearprop}). In Section \ref{sec:contact}, we study a saturated modulus pair: we prove the lower bound for the dissipation (Proposition \ref{dissipationprop}) and the velocity estimate \eqref{eq:intro-velocity} (Proposition \ref{velocitycontact}), and we combine them into the first-contact criterion (Proposition \ref{firstcontactprop}). In Section \ref{sec:log}, we propagate the logarithmic modulus for arbitrary amplitude and derive the truncated sum bound \eqref{eq:intro-truncated} (Theorem \ref{logtheorem}). In Section \ref{sec:holder}, we propagate a H\"older modulus (Theorem \ref{holdertheorem}), prove its exponential decay (Corollary \ref{cor:exponential-holder}), and complete the proof of Theorem \ref{thm:main}. In Appendix A, we prove the time-weighted H\"older estimates that are used in the proof of Theorem 1.1.

\section{Preliminaries} \label{sec:prelim}

In this section, we introduce notation and collect facts that will be used throughout the paper.

\subsection{Conventions}
Let $\TT^2 = (\RR/2\pi\ZZ)^2$. We identify periodic functions on $\TT^2$ with $2\pi\ZZ^2$-periodic functions on $\RR^2$. For $h \in \RR^2$ and a function $f$ on $\TT^2$, we write 
\be 
\delta_h f(x) = f(x + h) - f(x),
\ee 
and we denote the H\"older seminorm by 
\be \label{eq:holder-seminorm}
[f]_{C^{\alpha}} = \sup\left\{\frac{|\delta_h f(x)|}{|h|^{\alpha}} : x \in \TT^2, \ h \in [-\pi, \pi]^2 \setminus \left\{0\right\}\right\}, \quad 0 < \alpha < 1.
\ee 
For an integer $k\in \mathbb{N}$ and $0<\alpha<1$, we write
\begin{equation*}
	[f]_{C^{k+\alpha}} :=[\nabla_x^kf]_{C^{\alpha}},~~~||f||_{C^{k+\alpha}}=||f||_{L^\infty}+[\nabla_x^kf]_{C^{\alpha}}.
\end{equation*}
We write $\|f\|_{L^p}$ for the norm of $f$ in $L^p(\TT^2)$, $1 \le p \le \infty$. We let $Q_0 = [-\pi, \pi)^2$ be the fundamental domain of $\TT^2$, and for $x \in \TT^2$, $|x|$ denotes the Euclidean norm of the representative of $x$ in $[-\pi, \pi]^2$. The letters $C$ and $c$ denote positive constants whose value may change from line to line; their dependence on parameters is indicated when it matters.

\subsection{Fourier series and the dissipative operator}
The Fourier coefficients and the Fourier series of a function $f$ on $\TT^2$ are 
\be \label{eq:Fourier}
\widehat{f}(n) = \frac{1}{(2\pi)^2} \int_{\TT^2} f(x) e^{-in \cdot x} dx, \qquad f(x) = \sum\limits_{n \in \ZZ^2} \widehat{f}(n) e^{in \cdot x}.
\ee 
Convolution on $\TT^2$ is defined by $(g * f)(x) = \int_{\TT^2} g(z) f(x - z) dz$, so that $\widehat{g * f}(n) = (2\pi)^2 \widehat{g}(n) \widehat{f}(n)$. For a bounded function $m$ on $\ZZ^2$, we denote by $m(D)$ the Fourier multiplier defined by $\widehat{m(D) f}(n) = m(n) \widehat{f}(n)$. Fourier multipliers commute with translations and with each other.

For smooth $f$, the operator $\Lambda$ is given by 
\be \label{eq:K-kernel}
\Lambda f(x) = \mathrm{P.V.} \int_{\TT^2} K(z) (f(x) - f(x - z)) dz, \qquad K(z) = c_* \sum\limits_{\nu \in \ZZ^2} \frac{1}{|z + 2\pi\nu|^3},
\ee 
with an absolute constant $c_* > 0$. The kernel $K$ is positive and even, and keeping only the term $\nu = 0$ in the lattice sum gives $K(z) \ge c_* |z|^{-3}$ for $z \in Q_0 \setminus \left\{0\right\}$. We also have $K(z) \le C_* |z|^{-3}$ for $z \in Q_0 \setminus \left\{0\right\}$, with an absolute constant $C_* > 0$, because the sum over $\nu \ne 0$ is uniformly bounded on $Q_0$ and $|z| \le \sqrt{2}\pi$ there. In particular, if $x_0$ is a maximum point of a smooth function $f$, then the integrand in \eqref{eq:K-kernel} is nonnegative at $x = x_0$, and thus $\Lambda f(x_0) \ge 0$. Moreover, for smooth $f$, it holds that 
\be \label{eq:D-identity}
f \Lambda f = \frac{1}{2} \Lambda(f^2) + D[f], \qquad D[f](x) = \frac{1}{2} \int_{\TT^2} K(z) |f(x) - f(x - z)|^2 dz.
\ee 
Indeed, by \eqref{eq:K-kernel}, the difference $f(x)\Lambda f(x) - \frac{1}{2}\Lambda(f^2)(x)$ is the principal value integral of $K(z)$ against $f(x)(f(x) - f(x - z)) - \frac{1}{2}(f(x)^2 - f(x - z)^2) = \frac{1}{2}(f(x) - f(x - z))^2$, and the latter integral converges absolutely. We call $D[f](x)$ the dissipation of $f$ at the point $x$.

The operators $\Lambda$, $R$, and $\PP$ in \eqref{eq:main} are the Fourier multipliers 
\be \label{eq:symbols}
\widehat{\Lambda f}(n) = |n| \widehat{f}(n), \qquad \widehat{Rf}(n) = i\frac{n}{|n|} \widehat{f}(n), \qquad \widehat{\PP F}(n) = P_n \widehat{F}(n),
\ee 
with the convention $\widehat{Rf}(0) = 0$, and where 
\be \label{eq:Pn}
P_n = I - \frac{n \otimes n}{|n|^2} \quad (n \neq 0), \qquad P_0 = I.
\ee 
The operators $R$ and $\PP$ are bounded on $L^p(\TT^2)$ for $1 < p < \infty$ and on every Sobolev space $H^s(\TT^2)$. We emphasize that they are not bounded on $L^{\infty}(\TT^2)$; the whole difficulty of \eqref{eq:main} at the $L^{\infty}$ endpoint stems from this fact.

\subsection{Littlewood--Paley decomposition}
We fix a radial function $\chi \in C_c^{\infty}(\RR^2)$ with $0 \le \chi \le 1$, $\chi = 1$ on $\left\{|\xi| \le \frac{3}{4}\right\}$, and $\supp \chi \subset \left\{|\xi| < \frac{4}{3}\right\}$, and we set $\varphi(\xi) = \chi(\xi/2) - \chi(\xi)$. Then $\varphi$ is supported in the annulus 
\be \label{eq:annulus}
\mathcal{C} = \left\{\xi \in \RR^2 : \frac{3}{4} \le |\xi| \le \frac{8}{3}\right\},
\ee 
and $\chi(\xi) + \sum_{j \ge 0} \varphi(2^{-j}\xi) = 1$ for every $\xi \in \RR^2$. Restricting these functions to the lattice $\ZZ^2$ defines the inhomogeneous dyadic blocks on $\TT^2$, 
\be \label{eq:LP-def}
\Delta_{-1} f = \sum\limits_{n \in \ZZ^2} \chi(n) \widehat{f}(n) e^{in \cdot x}, \qquad \Delta_j f = \sum\limits_{n \in \ZZ^2} \varphi(2^{-j}n) \widehat{f}(n) e^{in \cdot x} \quad (j \ge 0),
\ee 
that is, $\Delta_{-1} = \chi(D)$ and $\Delta_j = \varphi(2^{-j}D)$ for $j \ge 0$. Each $\Delta_j f$ is a trigonometric polynomial, and evaluating the partition of unity at $\xi = n$ shows that $f = \sum_{j \ge -1} \Delta_j f$ for every $f \in L^1(\TT^2)$, with convergence in $L^p$ when $f \in L^p$, $1 \le p < \infty$, and in $C^{\infty}$ when $f$ is smooth. The partial sums are 
\be \label{eq:Sj-def}
S_j = \chi(2^{-j}D) = \sum\limits_{k = -1}^{j - 1} \Delta_k \quad (j \ge 0), \qquad S_j = 0 \quad (j \le -1).
\ee 
On the lattice, we have 
\be \label{eq:LP-support}
\supp \widehat{\Delta_{-1} f} \subset \left\{n \in \ZZ^2 : |n| \le 1\right\} = \left\{0, \pm e_1, \pm e_2\right\}, 
\qquad 
\supp \widehat{\Delta_j f} \subset 2^j \mathcal{C} \quad (j \ge 0).
\ee 
Thus $\Delta_{-1}$ has range of dimension at most five, and $\Delta_j \Delta_k = 0$ whenever $|j - k| \ge 2$. 

We also fix a radial function $\widetilde{\varphi} \in C_c^{\infty}(\RR^2)$ such that 
\be \label{eq:fattened}
\widetilde{\varphi} = 1 \ \text{on} \ \mathcal{C}, \qquad \supp \widetilde{\varphi} \subset \widetilde{\mathcal{C}} := \left\{\xi \in \RR^2 : \frac{1}{2} \le |\xi| \le 3\right\}.
\ee 
Such a function exists because $\mathcal{C}$ lies in the interior of $\widetilde{\mathcal{C}}$. Then $\widetilde{\varphi}(2^{-j}D)\Delta_j = \Delta_j$ for $j \ge 0$. This fattened cutoff allows us to insert a smooth compactly supported frequency localization into a bilinear symbol without altering the dyadic blocks on which it acts. 

We use the following Bernstein inequalities on $\TT^2$; see \cite{BCD}.
The usual Bernstein inequalities, paraproduct estimates, and Besov embeddings hold on $\TT^2$ with the same proofs as on $\RR^2$; see \cite{BCD}. The ones used most often are 
\be \label{eq:Bernstein}
\|\Delta_j f\|_{L^p} \le C\|f\|_{L^p}, \qquad \|\nabla \Delta_j f\|_{L^p} \le C 2^j \|\Delta_j f\|_{L^p}, \qquad \|\Delta_j f\|_{L^{\infty}} \le C 2^{\frac{2j}{p}} \|\Delta_j f\|_{L^p},
\ee 
for $1 \le p \le \infty$ and $j \ge 0$, and with $2^j$ replaced by $1$ when $j = -1$.

\subsection{Averaging kernels}

We use the device of re-averaging at scale $j$ with rescaled positive kernels. Their template is fixed below, and its choice is of course not unique.
 The model kernels have polynomial decay of order $10$, and the kernel bounds use symbol derivatives up to order $40$. For an integer $j \ge 0$, we write 
\be \label{kappa}
\kappa_j(X) = 2^{2j} (1 + 2^j |X|)^{-10}, \quad X \in \RR^2,
\ee 
and we define the periodic averaging kernels 
\be \label{eq:Phi-def}
\Phi_j(z) = c_{\Phi} \sum\limits_{\nu \in \ZZ^2} \kappa_j(z + 2\pi\nu) \quad (j \ge 0), \qquad \Phi_{-1}(z) \equiv \frac{1}{(2\pi)^2},
\ee 
where $c_{\Phi} = 36/\pi$. We denote by $c_1 = \int_{\RR^2} (1 + |Y|)^{-10} dY = \pi/36 = c_{\Phi}^{-1}$. The change of variables $Y = 2^{-j}Y'$ gives $\int_{\RR^2} \kappa_j(Y) dY = c_1$ for every $j \ge 0$, and unfolding the lattice sum shows that $\int_{\TT^2} \Phi_j(z) dz = c_{\Phi} c_1 = 1$. Each $\Phi_j$ is continuous, even, and strictly positive on $\TT^2$, and for $j \ge 0$ it is concentrated at the spatial scale $2^{-j}$, with polynomial tails of order $10$. Since each $\Phi_j$ is nonnegative with integral one, and $\Phi_{-1}$ is constant, we have, for every $j \ge -1$, 
\be \label{eq:Phi-L1}
\|\Phi_j\|_{L^1} = 1, \qquad \Phi_j * |f| \le \|f\|_{L^{\infty}}, \qquad \|f\|_{L^1} = (2\pi)^2 (\Phi_{-1} * |f|)(x) \ \text{for every} \ x \in \TT^2.
\ee 
We shall also use a lower bound that is uniform over finitely many scales: for every integer $J \ge -1$, 
\be \label{eq:Phi-lower}
\Phi_j \ge c_J := \min\left\{(2\pi)^{-2}, c_{\Phi}(1 + 2^J \sqrt{2}\pi)^{-10}\right\} > 0 \quad \text{on} \ \TT^2, \quad \text{for} \ -1 \le j \le J.
\ee 
For $j = -1$ this is immediate. For $0 \le j \le J$, we represent $z \in \TT^2$ by a point of $[-\pi, \pi]^2$, so that $|z| \le \sqrt{2}\pi$, and we keep only the term $\nu = 0$ in \eqref{eq:Phi-def}, which gives $\Phi_j(z) \ge c_{\Phi} 2^{2j} (1 + 2^j\sqrt{2}\pi)^{-10} \ge c_{\Phi}(1 + 2^J\sqrt{2}\pi)^{-10}$.

For $M \in C_c^{\infty}(\RR^2)$, we use the inverse Fourier transform $\check{M}(Y) = (2\pi)^{-2} \int_{\RR^2} M(\xi) e^{i\xi \cdot Y} d\xi$, so that $M(\xi) = \int_{\RR^2} \check{M}(Y) e^{-i\xi \cdot Y} dY$. Note that on $\RR^2$ the factor $(2\pi)^{-2}$ is attached to the inverse transform, whereas for Fourier series on $\TT^2$ it is attached to the coefficients \eqref{eq:Fourier}. We use the identity $(1 - \Delta_{\xi})^{10} e^{i\xi\cdot Y} = (1 + |Y|^2)^{10} e^{i\xi\cdot Y}$ and integrate by parts in $\xi$, and we obtain 
\begin{equation}\label{a1}
	|\check{M}(Y)| = \frac{(1 + |Y|^2)^{-10}}{(2\pi)^2} \left|\int_{\RR^2} \left((1 - \Delta_{\xi})^{10} M\right)(\xi) e^{i\xi\cdot Y} d\xi \right| \le C \|M\|_{W^{20,1}} (1 + |Y|)^{-10}.
\end{equation}
The next proposition collects all the properties of the averaging kernels that are used in the paper.

\begin{proposition} \label{kernelprop}
The following statements hold.
\begin{enumerate}
\item[(a)] Let $S \subset \RR^2$ be compact, let $M \in C_c^{\infty}(\RR^2)$ with $\supp M \subset S$, let $k \ge 0$ be an integer, and set $m(\xi) = M(2^{-k}\xi)$. Then $m(D) f = k_m * f$ for every $f \in L^1(\TT^2)$, where the kernel 
\be \label{eq:multiplier-kernel}
k_m(z) = \sum\limits_{\mu \in \ZZ^2} 2^{2k} \check{M}(2^k(z + 2\pi\mu)) \quad \text{satisfies} \quad |k_m(z)| \le C_S \|M\|_{C^{40}} \Phi_k(z), \quad z \in \TT^2.
\ee 
Consequently, $\|m(D) f\|_{L^p} \le C_S \|M\|_{C^{40}} \|f\|_{L^p}$ for all $1 \le p \le \infty$.  The constant $C_S$ depends only on $S$; in particular, it does not depend on $k$. Moreover, for every $j \ge -1$, the kernel $\psi_j$ of $\Delta_j$, defined by $\Delta_j f = \psi_j * f$, obeys 
\be \label{eq:Kj-basic}
|\psi_j(z)| \le C \Phi_j(z), \quad z \in \TT^2,
\ee 
and for $j \ge 0$ the kernel $\psi_j$ has zero mean, so that for every $f \in L^1(\TT^2)$ and almost every $x \in \TT^2$, 
\be \label{eq:LP-increment}
\Delta_j f(x) = \int_{\TT^2} \psi_j(z) (f(x - z) - f(x)) dz, \qquad |\Delta_j f(x)| \le C \int_{\TT^2} \Phi_j(h) |\delta_h f(x)| dh.
\ee 
\end{enumerate}
In the remaining statements, $m$, $k$, and $j$ are integers with $0 \le m \le k$ and $j \ge 0$.
\begin{enumerate}
\item[(b)] For every $x \in \TT^2$, 
\be \label{twoscale}
(\Phi_m * \Phi_k)(x) \le C \Phi_m(x) \quad \text{and} \quad (\Phi_m * |\psi_k|)(x) \le C \Phi_m(x).
\ee 
\item[(c)] The kernel $\Phi_j$ obeys 
\be \label{moment}
\int_{\TT^2} |z|^{\gamma} \Phi_j(z) dz \le C_{\gamma} 2^{-\gamma j},
\ee 
for every $0 \le \gamma < 8$. In particular, 
\be \label{phisquare}
\int_{\TT^2} \frac{|\Phi_j(z)|^2}{K(z)} dz \le C 2^{-j}.
\ee 
\item[(d)] For every real-valued smooth periodic function $g$ and every $x \in \TT^2$, 
\be \label{localaverage}
(\Phi_m * |\Delta_k g|)(x) 
\le C \int_{\TT^2} \Phi_m(z) |g(x - z) - g(x)| dz 
\le C 2^{-\frac{m}{2}} \sqrt{D[g](x)}.
\ee 
\end{enumerate}
In (b)--(d), $C$ depends only on the Littlewood--Paley cutoffs and on the kernel $K$; it is independent of $m$, $k$, $j$, $g$, and $x$. The constant $C_{\gamma}$ in \eqref{moment} may also depend on $\gamma$, but is bounded uniformly for $0 \le \gamma \le 1$.
\end{proposition}

\begin{proof}
Unfolding the periodized kernel gives $\widehat{k_m}(n) = (2\pi)^{-2}m(n)$, and hence $m(D)f = k_m * f$. Periodizing \eqref{a1} and using $\|M\|_{W^{20,1}} \le C_S\|M\|_{C^{40}}$ gives \eqref{eq:multiplier-kernel}. The $L^p$ bound follows from Young's inequality and $\|\Phi_k\|_{L^1} = 1$. For $j \ge 0$, the bound for $\psi_j$ follows by taking $M = \varphi$; for $j = -1$, we use $|\psi_{-1}| \le 5\Phi_{-1}$. Since $\psi_j$ has zero mean for $j \ge 0$, subtracting $f(x)$ inside the convolution gives \eqref{eq:LP-increment}. This proves (a).

For (b), we first estimate the Euclidean convolution
\[
(\kappa_m * \kappa_k)(x) = \int_{\RR^2} \kappa_m(x-y)\kappa_k(y)\,dy.
\]
We split the integral into the three regions
\[
|y| \ge 2|x|, \qquad |y| \le |x|/2, \qquad |x|/2 < |y| < 2|x|.
\]
On each of the first two regions, $\kappa_m(x-y) \le C\kappa_m(x)$, so the contribution is bounded by $C\kappa_m(x)$. On the remaining region, $\kappa_k(y) \le C\kappa_k(x)$, and the change of variables $z=x-y$ gives
\[
\begin{aligned}
\int_{|x|/2<|y|<2|x|} \kappa_m(x-y)\kappa_k(y)\,dy
&\le C\kappa_k(x)\int_{|z|\le 3|x|}\kappa_m(z)\,dz\\
&\le C\kappa_k(x)\min\{1,2^m|x|\}^2
\le C\kappa_m(x).
\end{aligned}
\]
Here the last inequality follows from $m \le k$, by considering $2^m|x| \le 1$ and $2^m|x| \ge 1$ separately. Periodizing this convolution bound, we obtain
\[
(\Phi_m * \Phi_k)(x)
= c_{\Phi}^2 \sum_{\nu\in\ZZ^2}(\kappa_m * \kappa_k)(x+2\pi\nu)
\le C\Phi_m(x).
\]
The second inequality in \eqref{twoscale} follows from $|\psi_k|\le C\Phi_k$.

To prove (c), recall that, for $z\in Q_0$ and $\nu\in\ZZ^2$,
\begin{align}
|z+2\pi\nu| &\ge |z|, \label{geo1}\\
|z+2\pi\nu| &\ge \pi(2-\sqrt{2})|\nu| \qquad (\nu\ne0). \label{geo2}
\end{align}
Thus, unfolding the lattice sum and changing variables, we get
\[
\int_{\TT^2}|z|^{\gamma}\Phi_j(z)\,dz
\le c_{\Phi}\int_{\RR^2}|z|^{\gamma}\kappa_j(z)\,dz
= c_{\Phi}2^{-\gamma j}\int_{\RR^2}\frac{|w|^{\gamma}}{(1+|w|)^{10}}\,dw
\le C_{\gamma}2^{-\gamma j}.
\]
The last integral is finite for $0\le\gamma<8$ and bounded uniformly for $0\le\gamma\le1$. Moreover, \eqref{geo2} gives
\[
\Phi_j(z)\le C\bigl(\kappa_j(z)+2^{-8j}\bigr)\le C\kappa_j(z),
\qquad z\in Q_0,
\]
where the last inequality uses $\kappa_j(z)\ge c2^{-8j}$ on $Q_0$. Since $\kappa_j\le 2^{2j}$ and $K(z)\ge c_*|z|^{-3}$, it follows that
\[
\int_{\TT^2}\frac{|\Phi_j(z)|^2}{K(z)}\,dz
\le C\int_{Q_0}|z|^3\kappa_j(z)^2\,dz
\le C2^{2j}\int_{\RR^2}|z|^3\kappa_j(z)\,dz
\le C2^{-j},
\]
which proves \eqref{phisquare}.

Finally, we prove (d). Fix $x\in\TT^2$. Since $\psi_k$ has zero mean,
\[
\Delta_k g(y)=\int_{\TT^2}\psi_k(y-z)\bigl(g(z)-g(x)\bigr)\,dz.
\]
Taking absolute values, convolving with $\Phi_m$, and applying Tonelli's theorem and \eqref{twoscale}, we obtain
\[
\begin{aligned}
(\Phi_m * |\Delta_k g|)(x)
&\le \int_{\TT^2}(\Phi_m * |\psi_k|)(x-z)|g(z)-g(x)|\,dz\\
&\le C\int_{\TT^2}\Phi_m(z)|g(x-z)-g(x)|\,dz.
\end{aligned}
\]
By Cauchy--Schwarz, \eqref{phisquare}, and \eqref{eq:D-identity},
\[
\begin{aligned}
\int_{\TT^2}\Phi_m(z)|g(x-z)-g(x)|\,dz
&\le \left(\int_{\TT^2}\frac{|\Phi_m(z)|^2}{K(z)}\,dz\right)^{1/2}
\left(\int_{\TT^2}K(z)|g(x-z)-g(x)|^2\,dz\right)^{1/2}\\
&\le C2^{-m/2}\sqrt{D[g](x)}.
\end{aligned}
\]
\end{proof}

\subsection{Known results for system \eqref{eq:main}} 
For smooth real-valued zero-mean initial data, the periodic local theory gives a unique maximal smooth solution on $[0,T_*)$; see \cite{AI} for the corresponding strong-solution theory. Periodic Galerkin approximation uses the estimate
\be \label{eq:local-H3-estimate}
\frac{d}{dt}\|q(t)\|_{H^3}^2
+2\|\Lambda^{1/2}q(t)\|_{H^3}^2
\le C\|q(t)\|_{H^3}^4,
\ee
which follows from $\|u\|_{H^3}\le C\|q\|_{H^3}^2$ and the divergence-free transport estimate. If $T_*<\infty$, then
\be \label{eq:blowup}
\limsup_{t\uparrow T_*}\|q(t)\|_{H^3}=\infty.
\ee
The system \eqref{eq:main} obeys the maximum principle, namely, for smooth solutions $q$ on $\TT^2 \times [0, T]$ with initial condition $q_0$, we have 
\be \label{eq:max-principle}
\|q(t)\|_{L^{\infty}} \le \|q_0\|_{L^{\infty}}, \quad 0 \le t \le T.
\ee 

\section{Dyadic kernel decomposition} \label{sec:dyadic}

The velocity $u = -\PP(qRq)$ is quadratic in $q$, and the factor $Rq$ is not controlled in $L^{\infty}$ by $\|q\|_{L^{\infty}}$. It is therefore essential not to estimate the two factors of $qRq$ separately. Instead, we work with the symmetric bilinear operator 
\be \label{eq:B-def}
\B(a, b) = -\frac{1}{2}\PP(aRb + bRa),
\ee 
so that the velocity in \eqref{eq:main} is $u = \B(q, q)$. The operator $\B$ is symmetric and commutes with translations. All operators in this section are bilinear Fourier multipliers on $\TT^2$: for a bounded function $\sigma$ on $\ZZ^2 \times \ZZ^2$, we write 
\be \label{eq:Tsigma}
T_{\sigma}(a, b)(x) = \sum\limits_{\xi, \eta \in \ZZ^2} \sigma(\xi, \eta) \widehat{a}(\xi) \widehat{b}(\eta) e^{i(\xi + \eta)\cdot x}.
\ee 
For vector-valued $\sigma$, all statements below apply componentwise. By \eqref{eq:symbols}, we have $\B = T_{\mathfrak{m}}$ with the symbol 
\be \label{eq:symbol}
\mathfrak{m}(\xi, \eta) = -\frac{i}{2} P_{\xi + \eta}\left(\frac{\xi}{|\xi|} + \frac{\eta}{|\eta|}\right),
\ee 
where $P_n$ is the projection defined in \eqref{eq:Pn}, and where $0/|0| := 0$, in accordance with the convention $\widehat{Rf}(0) = 0$. The same formula defines $\mathfrak{m}$ on $\RR^2 \times \RR^2$; it is homogeneous of degree zero and smooth away from $\left\{\xi = 0\right\}$, $\left\{\eta = 0\right\}$, and $\left\{\xi + \eta = 0\right\}$. Since $|P_n v| \le |v|$ and $P_n n = 0$, the symbol satisfies 
\be \label{eq:symbol-props}
|\mathfrak{m}(\xi, \eta)| \le 1, \qquad \mathfrak{m}(\xi, -\xi) = \mathfrak{m}(0, \eta) = \mathfrak{m}(\xi, 0) = 0, \qquad \xi, \eta \in \ZZ^2.
\ee 
Hence, for trigonometric polynomials $a$ and $b$, the zero modes $\widehat{a}(0)$ and $\widehat{b}(0)$ do not contribute to $\B(a, b)$, and $\B(a, b)$ has zero mean. The symmetrization produces a cancellation: the factor $\frac{\xi}{|\xi|} + \frac{\eta}{|\eta|}$ vanishes on the antidiagonal $\eta = -\xi$. This cancellation matters when two comparable input frequencies of size $2^j$ produce an output frequency of size much smaller than $2^j$.

For integers $j, k \ge -1$ and functions $a, b \in L^1(\TT^2)$, we decompose 
\be \label{eq:B-decomposition}
\B(\Delta_j a, \Delta_k b) = \mathcal{R}_{jk}(\Delta_j a, \Delta_k b) + \H_{jk}(\Delta_j a, \Delta_k b),
\ee 
where the high-high-to-low part is 
\be \label{eq:H-def}
\H_{jk}(\Delta_j a, \Delta_k b) = 
\begin{cases}
S_{j-5}\B(\Delta_j a, \Delta_k b) = \sum\limits_{\ell = -1}^{j - 6} \Delta_{\ell} \B(\Delta_j a, \Delta_k b), & |j - k| \le 4, \\[6pt]
0, & |j - k| \ge 5,
\end{cases}
\ee 
and the remainder $\mathcal{R}_{jk}(\Delta_j a, \Delta_k b)$ is the regular part:
\be \label{eq:R-def}
\mathcal{R}_{jk}(\Delta_j a, \Delta_k b) =
\begin{cases}
(I-S_{j-5})\B(\Delta_j a, \Delta_k b), & |j-k|\le 4, \\[6pt]
\B(\Delta_j a, \Delta_k b), & |j-k|\ge 5.
\end{cases}
\ee
Here $I$ denotes the identity operator.

The part $\H_{jk}$ collects interactions where the input frequencies $\xi$ and $\eta$ have comparable magnitudes and nearly cancel, producing a much smaller output frequency $\xi+\eta$. The remaining part $\mathcal R_{jk}$ has a smooth localized symbol, apart from finitely many low blocks treated separately. We estimate $\mathcal R_{jk}$ using this smoothness, and $\H_{jk}$ using the cancellation at $\eta=-\xi$.

Since $\mathfrak{m}$ is neither smooth nor decaying, the kernel estimates below apply only to localized symbols. If $\sigma$ has finitely many nonzero values, then $T_{\sigma}(a, b)$ is a trigonometric polynomial for all $a, b \in L^1(\TT^2)$, and so is the periodic kernel 
\be \label{eq:periodic-kernel}
K_{\sigma}(y, z) = \frac{1}{(2\pi)^4} \sum\limits_{\xi, \eta \in \ZZ^2} \sigma(\xi, \eta) e^{i(\xi \cdot y + \eta \cdot z)}, \quad y, z \in \TT^2.
\ee 
Using $\int_{\TT^2} a(x - y) e^{i\xi\cdot y} dy = (2\pi)^2 \widehat{a}(\xi) e^{i\xi\cdot x}$ and its analogue for $b$, we find 
\be \label{eq:kernel-representation}
T_{\sigma}(a, b)(x) = \iint_{\TT^2 \times \TT^2} K_{\sigma}(y, z) a(x - y) b(x - z) dy dz,
\ee 
and in particular 
\be \label{eq:Tsigma-Linfty}
\|T_{\sigma}(a, b)\|_{L^{\infty}} \le \|K_{\sigma}\|_{L^1(\TT^2 \times \TT^2)} \|a\|_{L^{\infty}} \|b\|_{L^{\infty}}.
\ee 
The block $\Delta_{-1}$ contains the zero frequency, near which $\mathfrak{m}$ is not smooth. By \eqref{eq:symbol-props}, this frequency plays no role, and $\Delta_{-1}$ may be replaced by a multiplier whose symbol is smooth and vanishes near the origin. Indeed, by \eqref{eq:LP-support}, the only nonzero lattice points at which $\chi$ can be nonzero are $\pm e_1$ and $\pm e_2$; these lie in $\mathcal{C}$, so that $\widetilde{\varphi} = 1$ there, while $\widetilde{\varphi}(0) = 0$. Hence $(\chi\widetilde{\varphi})(D) f = \widetilde{\varphi}(D)\Delta_{-1} f = \Delta_{-1} f - \widehat{f}(0)$ for every $f$. Since $\Delta_j a$ and $\Delta_k b$ are trigonometric polynomials, the preceding observation and $\widetilde{\varphi}(2^{-j}D)\Delta_j = \Delta_j$ for $j \ge 0$ give, for all $a, b \in L^1(\TT^2)$ and all $j, k \ge -1$, 
\be \label{eq:low-replacement}
\begin{aligned}
&\B(\Delta_j a, \Delta_k b) = \B\left(\widetilde{\varphi}(2^{-\max\{j, 0\}}D)\Delta_j a, \widetilde{\varphi}(2^{-\max\{k, 0\}}D)\Delta_k b\right), 
\\&\Delta_{-1}\B(\Delta_j a, \Delta_k b) = (\chi\widetilde{\varphi})(D)\B(\Delta_j a, \Delta_k b),
\end{aligned}
\ee 
where the second identity uses that $\B(\Delta_j a, \Delta_k b)$ has zero mean. Note that $\chi\widetilde{\varphi}$ is supported in $\left\{\frac{1}{2} \le |\xi| \le \frac{4}{3}\right\}$.

\begin{proposition} \label{bilinearprop}
 There is a positive constant $C$, depending only on the Littlewood--Paley cutoffs and on the kernel $K$, such that for all $a, b \in L^1(\TT^2)$, all integers $j, k \ge -1$, and all $x \in \TT^2$, the following statements hold.
\begin{enumerate}
\item[(a)] The regular part can be localized in the second input, 
\be \label{regA}
|\mathcal{R}_{jk}(\Delta_j a, \Delta_k b)(x)| \le C\|\Delta_j a\|_{L^{\infty}} (\Phi_k * |\Delta_k b|)(x),
\ee 
and in the first input, 
\be \label{regB}
|\mathcal{R}_{jk}(\Delta_j a, \Delta_k b)(x)| \le C\|\Delta_k b\|_{L^{\infty}} (\Phi_j * |\Delta_j a|)(x).
\ee 
\item[(b)] If $j \ge 5$, $|j - k| \le 4$, and $-1 \le \ell \le j - 6$, then 
\be \label{eq:HHL-block}
\|\Delta_{\ell}\B(\Delta_j a, \Delta_k b)\|_{L^{\infty}} \le C 2^{\ell - j} \|\Delta_j a\|_{L^{\infty}} \|\Delta_k b\|_{L^{\infty}}.
\ee 
Consequently, 
\be \label{eq:HHL-sum}
\|\H_{jk}(\Delta_j a, \Delta_k b)\|_{L^{\infty}} \le C\|\Delta_j a\|_{L^{\infty}} \|\Delta_k b\|_{L^{\infty}}, 
\qquad 
\|\B(\Delta_j a, \Delta_k b)\|_{L^{\infty}} \le C\|\Delta_j a\|_{L^{\infty}} \|\Delta_k b\|_{L^{\infty}}.
\ee 
\item[(c)] If $j \ge 5$ and $|j - k| \le 4$, then for every real-valued smooth periodic function $g$, 
\be \label{hhl}
|\H_{jk}(\Delta_j a, \Delta_k g)(x)| \le C 2^{-\frac{j}{2}} \|\Delta_j a\|_{L^{\infty}} \sqrt{D[g](x)}.
\ee 
\end{enumerate}
\end{proposition}

\begin{proof} The proof is divided into four steps.\\
\smallskip\noindent
{\bf{Step 1.}} Let $A > 0$, let $M = M(p, q) \in C_c^{\infty}(\RR^2 \times \RR^2)$ be supported in $\left\{|p| \le A, |q| \le A\right\}$, let $j_1, j_2 \ge 0$ be integers, and put $\sigma(\xi, \eta) = M(2^{-j_1}\xi, 2^{-j_2}\eta)$ for $\xi, \eta \in \ZZ^2$. We show that 
\be \label{eq:bilinear-kernel-pointwise}
|K_{\sigma}(y, z)| \le C_A \|M\|_{C^{40}} \Phi_{j_1}(y) \Phi_{j_2}(z), \quad y, z \in \TT^2,
\ee 
where $C_A$ depends only on $A$. To this end, for $i = 1, 2$ we use the finite differences $\delta_{\xi_i}\sigma(\xi, \eta) = \sigma(\xi + e_i, \eta) - \sigma(\xi, \eta)$ and $\delta_{\eta_i}\sigma(\xi, \eta) = \sigma(\xi, \eta + e_i) - \sigma(\xi, \eta)$, and for nonnegative multi-indices $\alpha, \beta$ we write $\delta_{\xi}^{\alpha} = \delta_{\xi_1}^{\alpha_1}\delta_{\xi_2}^{\alpha_2}$ and $\delta_{\eta}^{\beta} = \delta_{\eta_1}^{\beta_1}\delta_{\eta_2}^{\beta_2}$, where powers denote repeated application. By the fundamental theorem of calculus, for $|\alpha|, |\beta| \le 10$, 
\be \label{findiff}
|\delta_{\xi}^{\alpha}\delta_{\eta}^{\beta}\sigma(\xi, \eta)| \le 2^{-j_1|\alpha|} 2^{-j_2|\beta|} \|M\|_{C^{20}}.
\ee 
Moreover, $\delta_{\xi}^{\alpha}\delta_{\eta}^{\beta}\sigma(\xi, \eta) = 0$ unless $|\xi| \le A2^{j_1} + 20$ and $|\eta| \le A2^{j_2} + 20$, and since $2^{j_1}, 2^{j_2} \ge 1$, this set contains at most $C_A 2^{2j_1} 2^{2j_2}$ lattice points. For $\theta \in [-\pi,\pi]^2$ and a nonnegative multi-index $\alpha$, put $w_{\alpha}(\theta) = (e^{-i\theta_1} - 1)^{\alpha_1}(e^{-i\theta_2} - 1)^{\alpha_2}$. Then $|w_{\alpha}(\theta)|\gtrsim |\theta_1|^{\alpha_1}|\theta_2|^{\alpha_2}$. Summation by parts gives $w_{\alpha}(y) w_{\beta}(z) K_{\sigma}(y, z) = K_{\delta_{\xi}^{\alpha}\delta_{\eta}^{\beta}\sigma}(y, z)$. Thus, by \eqref{findiff}, for $|\alpha|, |\beta| \le 10$, 
\be \label{findiff2}
|w_{\alpha}(y)| |w_{\beta}(z)| |K_{\sigma}(y, z)| \le C_A \|M\|_{C^{20}}2^{(2 - |\alpha|)j_1} 2^{(2 - |\beta|)j_2}.
\ee 
If $2^{j_1}|y|\le1$, choose $\alpha=0$; otherwise choose $\alpha=10e_i$ with $|y_i|\ge |y|/\sqrt2$. Choosing $\beta$ similarly for $z$, we obtain
\[
|K_{\sigma}(y,z)|
\le C_A\|M\|_{C^{20}}
\frac{2^{2j_1}2^{2j_2}}{(1+2^{j_1}|y|)^{10}(1+2^{j_2}|z|)^{10}}.
\]
The definition of $\Phi_j$ and $\|M\|_{C^{20}}\le\|M\|_{C^{40}}$ give \eqref{eq:bilinear-kernel-pointwise}.\\
\smallskip\noindent
{\bf{Step 2.}} We prove (a) when $\max\left\{j, k\right\} \ge 9$. We first show that the regular part has a periodic kernel $K^{\mathcal{R}}_{jk}$ satisfying 
\be \label{regkernel}
\begin{aligned}
&\mathcal{R}_{jk}(\Delta_j a, \Delta_k b)(x) = \iint_{\TT^2 \times \TT^2} K^{\mathcal{R}}_{jk}(y, z) \Delta_j a(x - y) \Delta_k b(x - z) dy dz, 
\\&|K^{\mathcal{R}}_{jk}(y, z)| \le C\Phi_{\max\{j, 0\}}(y) \Phi_{\max\{k, 0\}}(z).
\end{aligned}
\ee 
If $|j - k| \le 4$, we have $\min\left\{j, k\right\} \ge \max\left\{j, k\right\} - 4 \ge 5$, and hence $j, k \ge 5$ and $S_{j-5} = \chi(2^{5-j}D)$. If $|j - k| \ge 5$, we have $|\max\left\{j, 0\right\} - \max\left\{k, 0\right\}| \ge 5$, because $\max\left\{j, k\right\} \ge 9$. We let $\theta_{jk}(n) = 1 - \chi(2^{5-j}n)1_{|j - k| \le 4}$. Then $\mathcal{R}_{jk}(\Delta_j a, \Delta_k b) = \theta_{jk}(D)\B(\Delta_j a, \Delta_k b)$, and \eqref{eq:low-replacement} gives $\mathcal{R}_{jk}(\Delta_j a, \Delta_k b) = T_{\sigma}(\Delta_j a, \Delta_k b)$ with 
\be 
\sigma(\xi, \eta) = \theta_{jk}(\xi + \eta)\widetilde{\varphi}(2^{-\max\{j, 0\}}\xi)\widetilde{\varphi}(2^{-\max\{k, 0\}}\eta)\mathfrak{m}(\xi, \eta).
\ee 
Since $P_n$ and $\xi/|\xi|$ are homogeneous of degree zero, we have $\sigma(\xi, \eta) = M_{jk}(2^{-\max\{j, 0\}}\xi, 2^{-\max\{k, 0\}}\eta)$, where 
\be \label{eq:regular-symbol}
M_{jk}(p, q) = -\frac{i}{2}\theta_{jk}\left(2^{\max\{j, 0\}}p + 2^{\max\{k, 0\}}q\right)\widetilde{\varphi}(p)\widetilde{\varphi}(q) P_{p + 2^{\max\{k, 0\} - \max\{j, 0\}}q}\left(\frac{p}{|p|} + \frac{q}{|q|}\right).
\ee 
Each $M_{jk}$ is supported in $\widetilde{\mathcal{C}} \times \widetilde{\mathcal{C}} \subset \left\{|p| \le 3, |q| \le 3\right\}$. It is easy to check that  $M_{jk} \in C_c^{\infty}(\RR^4)$ and  $\|M_{jk}\|_{C^{40}} \le C$ uniformly in $j$ and $k$.  Applying Step 1 with $(j_1, j_2) = (\max\left\{j, 0\right\}, \max\left\{k, 0\right\})$ and $A = 3$, and using \eqref{eq:kernel-representation}, we obtain \eqref{regkernel}.\\
Since $\Phi_0\le C\Phi_{-1}$ on $\TT^2$, \eqref{regkernel} gives 
\be 
|\mathcal{R}_{jk}(\Delta_j a, \Delta_k b)(x)| \le C\iint_{\TT^2 \times \TT^2}\Phi_j(y)\Phi_k(z)|\Delta_j a(x - y)||\Delta_k b(x - z)| dy dz.
\ee 
This proves \eqref{regA} and \eqref{regB} when $\max\left\{j, k\right\} \ge 9$.

If $\max\{j,k\}\le8$, the operator is a finite Fourier sum, and
\begin{align*}
	|\mathcal{R}_{jk}(\Delta_j a, \Delta_k b)(x) |\lesssim ||\widehat{\Delta_j a}||_{L^\infty}||\widehat{\Delta_k b}||_{L^\infty}.
\end{align*}
For $-1\le r\le8$, \eqref{eq:Phi-lower} gives
\[
\|\widehat{\Delta_r f}\|_{L^\infty}
\le C\|\Delta_r f\|_{L^1}
\le C(\Phi_r*|\Delta_r f|)(x).
\]
Together with $(\Phi_r*|\Delta_r f|)(x)\le\|\Delta_r f\|_{L^\infty}$, this proves \eqref{regA} and \eqref{regB} for the remaining pairs.

\smallskip\noindent
{\bf{Step 3.}} We prove (b). Let $j \ge 5$, $|j - k| \le 4$, and $-1 \le \ell \le j - 6$. We show that $\Delta_{\ell}\B(\Delta_j a, \Delta_k b)$ has a periodic kernel $K^{\ell}_{jk}$ satisfying 
\be \label{sheared}
\begin{aligned}
&\Delta_{\ell}\B(\Delta_j a, \Delta_k b)(x) = \iint_{\TT^2 \times \TT^2} K^{\ell}_{jk}(y, z)\Delta_j a(x - y)\Delta_k b(x - z) dy dz, 
\\&|K^{\ell}_{jk}(y, z)| \le C 2^{\max\{\ell, 0\} - j}\Phi_j(y - z)\Phi_{\max\{\ell, 0\}}(z).
\end{aligned}
\ee 
Integrating the kernel bound and using \eqref{eq:Phi-L1} together with $2^{\max\{\ell,0\}-j}\le2\,2^{\ell-j}$ gives \eqref{eq:HHL-block}. Summing, we obtain 
\be 
\begin{aligned}
	\|\H_{jk}(\Delta_j a, \Delta_k b)\|_{L^{\infty}} &\le \sum\limits_{\ell = -1}^{j - 6}\|\Delta_{\ell}\B(\Delta_j a, \Delta_k b)\|_{L^{\infty}} \le C\sum\limits_{\ell = -1}^{j - 6}2^{\ell - j}\|\Delta_j a\|_{L^{\infty}}\|\Delta_k b\|_{L^{\infty}} 
	\\&\le C\|\Delta_j a\|_{L^{\infty}}\|\Delta_k b\|_{L^{\infty}}.
\end{aligned}
\ee 
This proves the first bound in \eqref{eq:HHL-sum}. The second bound follows from \eqref{eq:B-decomposition}, the first bound, \eqref{regA}, and $\Phi_k*|\Delta_k b|\le\|\Delta_k b\|_{L^\infty}$.

Now we prove \eqref{sheared}. Let $\zeta = \varphi$ if $\ell \ge 0$ and $\zeta = \chi\widetilde{\varphi}$ if $\ell = -1$. Then
\[
\Delta_{\ell}\B(\Delta_j a,\Delta_k b)
=\zeta(2^{-\max\{\ell,0\}}D)\B(\Delta_j a,\Delta_k b).
\]
For $\ell\ge0$, this is the definition of $\Delta_\ell$; for $\ell=-1$, it follows from \eqref{eq:low-replacement}. In both cases, $\zeta$ is smooth and supported in $\left\{\frac{1}{2} \le |q| \le \frac{8}{3}\right\}$. Since $\widetilde{\varphi}(2^{-j}D)\Delta_j a = \Delta_j a$, we can write $\Delta_{\ell}\B(\Delta_j a, \Delta_k b) = T_{\sigma}(\Delta_j a, \Delta_k b)$ with 
\be 
\sigma(\xi, \eta) = \zeta(2^{-\max\{\ell, 0\}}(\xi + \eta))\widetilde{\varphi}(2^{-j}\xi)\mathfrak{m}(\xi, \eta).
\ee 
The symbol $\sigma$ has finitely many nonzero values, since $|\xi| \le 3\cdot 2^j$ and $|\xi + \eta| \le \frac{8}{3}\cdot 2^{\max\{\ell, 0\}}$ on its support; no cutoff in $\eta$ is needed. We set $\tau(\xi, n) = \sigma(\xi, n - \xi)$. Substituting $n = \xi + \eta$ in \eqref{eq:periodic-kernel} and using $\xi\cdot y + \eta\cdot z = \xi\cdot(y - z) + n\cdot z$, we obtain 
\be \label{eq:change-variables}
K_{\sigma}(y, z) = \frac{1}{(2\pi)^4}\sum\limits_{\xi, n \in \ZZ^2}\tau(\xi, n) e^{i(\xi\cdot(y - z) + n\cdot z)} = K_{\tau}(y - z, z).
\ee
We put $\lambda = 2^{\max\{\ell, 0\} - j}$; since $\max\left\{\ell, 0\right\} \le j - 5$, we have $\lambda \le 2^{-5}$. Let 
\be \label{eq:HHL-symbol}
M(p, q) = -\frac{i}{2}\widetilde{\varphi}(p)\zeta(q)P_q\left(\frac{p}{|p|} + \frac{\lambda q - p}{|\lambda q - p|}\right)
\ee 
on the support of $\widetilde{\varphi}(p)\zeta(q)$, and $M = 0$ elsewhere. At $\xi = 2^j p$ and $n = 2^{\max\{\ell, 0\}}q$, we have $\eta = n - \xi = 2^j(\lambda q - p)$, so that, by homogeneity, $P_n = P_q$, $\xi/|\xi| = p/|p|$, and $\eta/|\eta| = (\lambda q - p)/|\lambda q - p|$. Hence
\[
\tau(\xi,n)=M(2^{-j}\xi,2^{-\max\{\ell,0\}}n),
\qquad \xi,n\in\ZZ^2.
\]
 On the support of $\widetilde{\varphi}(p)\zeta(q)$, we have $|p|\ge\frac12$ and $|q|\le\frac83$, so that
$|s\lambda q-p|\ge\frac12-\frac1{12}=\frac5{12}$ for $0\le s\le1$. The identity
\[
\frac{p}{|p|}+\frac{\lambda q-p}{|\lambda q-p|}
=\lambda\int_0^1\frac{P_{s\lambda q-p}q}{|s\lambda q-p|}\,ds
\]
therefore gives, for every integer $0\le r\le40$,
\[
\left|\nabla_{p,q}^{r}\left(\frac{p}{|p|}+
\frac{\lambda q-p}{|\lambda q-p|}\right)\right|
\le C_r\lambda.
\]
Multiplying by the smooth cutoffs and $P_q$, we obtain
\be \label{eq:HHL-symbol-bound}
\|M\|_{C^{40}} \le C\lambda,
\ee 
with $C$ independent of $j$, $k$, and $\ell$. Applying Step 1 to $\tau$ with $(j_1, j_2) = (j, \max\left\{\ell, 0\right\})$, and using \eqref{eq:HHL-symbol-bound}, we obtain 
\be 
|K_{\tau}(y', z')| \le C2^{\max\{\ell, 0\} - j}\Phi_j(y')\Phi_{\max\{\ell, 0\}}(z'), \quad y', z' \in \TT^2.
\ee 
Taking $K^{\ell}_{jk} = K_{\sigma}$ and using \eqref{eq:change-variables}, we obtain \eqref{sheared}.

\smallskip\noindent
{\bf{Step 4.}} We prove (c). Let $-1 \le \ell \le j - 6$. Applying \eqref{sheared} with $b = g$, bounding $|\Delta_j a(x - y)|$ by $\|\Delta_j a\|_{L^{\infty}}$, and integrating first in $y$, we obtain 
\be 
\begin{aligned}
|\Delta_{\ell}\B(\Delta_j a, \Delta_k g)(x)| 
&\le C2^{\max\{\ell, 0\} - j}\|\Delta_j a\|_{L^{\infty}}(\Phi_{\max\{\ell, 0\}} * |\Delta_k g|)(x).
\end{aligned}
\ee 
Since $k\ge\max\{\ell,0\}\ge0$, Proposition \ref{kernelprop} (d), applied with $m = \max\left\{\ell, 0\right\}$, yields 
\be 
|\Delta_{\ell}\B(\Delta_j a, \Delta_k g)(x)| \le C2^{\frac{\max\{\ell, 0\}}{2} - j}\|\Delta_j a\|_{L^{\infty}}\sqrt{D[g](x)}.
\ee 
Summing over $-1 \le \ell \le j - 6$ in view of \eqref{eq:H-def}, and using 
\be 
2^{-j} + \sum\limits_{\ell = 0}^{j - 6}2^{\frac{\ell}{2} - j} \le 2^{-j} + \frac{2^{\frac{j - 5}{2} - j}}{\sqrt{2} - 1} \le C2^{-\frac{j}{2}},
\ee 
we obtain \eqref{hhl}. This completes the proof of Proposition \ref{bilinearprop}.
\end{proof}

\section{Estimates at a saturated modulus pair} \label{sec:contact}

At a pair where the modulus is attained, we bound the finite-difference dissipation from below. It also controls the velocity increment, up to a factor involving only dyadic charge blocks below the contact frequency. The charge need not be small.

A modulus of continuity $\omega:[0,\infty)\to[0,\infty)$ is continuous, nondecreasing and concave, with $\omega(0)=0$ and $\omega(\rho)>0$ for $\rho>0$. We assume
\be \label{growth}
\omega(\rho_2) \le \left(\frac{\rho_2}{\rho_1}\right)^{\frac{1}{4}} \omega(\rho_1), \quad 0 < \rho_1 \le \rho_2.
\ee
With $q$ extended periodically to $\mathbb R^2$, we say that it obeys $\omega$ if
\be \label{obeys}
|q(y + z) - q(y)| \le \omega(|z|), \quad y, z \in \mathbb{R}^2.
\ee
By periodicity, monotonicity of $\omega$, and \eqref{geo1}, it suffices to check \eqref{obeys} for $z\in[-\pi,\pi]^2$.

Wherever $\omega$ is differentiable at $\rho>0$, concavity and monotonicity give
\be \label{concave}
\omega(\rho + t) - \omega(\rho) \le \omega'(\rho) t \quad \text{for} \ t \ge 0, 
\qquad \text{and} \qquad 
0 \le \rho \omega'(\rho) \le \omega(\rho).
\ee

The constants depend only on the Littlewood--Paley cutoffs and the kernel $K$, and are independent of $\omega$.

\begin{proposition} \label{dissipationprop}
Let $\omega$ be a modulus of continuity satisfying \eqref{growth}, and let $q$ be a real-valued smooth periodic function obeying $\omega$. Let $x \in \TT^2$ and $h \in \mathbb{R}^2 \setminus \left\{0\right\}$, and suppose that 
\be 
|\delta_h q(x)| = \omega(|h|).
\ee 
Then it holds that 
\be \label{dissipationlower}
D[\delta_h q](x) \ge c_d \frac{\omega(|h|)^2}{|h|},
\ee 
where $c_d$ is a positive constant depending only on the constant $c_*$ in \eqref{eq:K-kernel}.\end{proposition}

\smallskip\noindent
\textbf{Remark.}
At a pair where the modulus is attained, \eqref{dissipationlower} improves the $L^\infty$-based nonlinear lower bound of \cite{CV}. In the present notation, that bound gives
\[
D[\delta_h q](x) \ge c\,\frac{|\delta_h q(x)|^3}{|h|\|q\|_{L^\infty}}
= c\,\frac{\omega(|h|)^3}{|h|\|q\|_{L^\infty}}.
\]
The new point here is that the modulus information and \eqref{growth} give the quadratic bound \eqref{dissipationlower}. Up to universal constants, the gain is $\|q\|_{L^\infty}/\omega(|h|)$, which is large when the saturated increment is small compared with the amplitude.
\smallskip

\begin{proof} The proof is a periodic version of the nonlinear lower-bound argument in \cite{CV}. WLOG, assume $\delta_h q(x) = \omega(|h|).$ By \eqref{eq:K-kernel} and \eqref{eq:D-identity}, we have 
	\be 
	D[\delta_h q](x) = \frac{c_*}{2} \sum\limits_{\nu \in \mathbb{Z}^2} \int_{Q_0} \frac{|\delta_h q(x) - \delta_h q(x - z)|^2}{|z + 2\pi\nu|^3} dz.
	\ee 
	Since the function $z \mapsto |\delta_h q(x) - \delta_h q(x - z)|^2$ is $2\pi\mathbb{Z}^2$-periodic,  the lattice sum gives
	\be \label{Rtwo}
	D[\delta_h q](x) = \frac{c_*}{2} \int_{\mathbb{R}^2} \frac{|\delta_h q(x) - \delta_h q(x - z)|^2}{|z|^3} dz.
	\ee 
	Let $\chi_{R/2}(z) = \chi(\frac{2z}{R})$. By H\"older's inequality, we obtain
	\begin{align}\nonumber
		D[\delta_h q](x) 
		&	\ge \frac{c_*}{2R^3} \int_{\mathbb{R}^2}\chi_{R/2}(z)  |\delta_h q(x) - \delta_h q(x - z)|^2 dz \\&\geq  \frac{c_*}{8R^5}||\chi||_{L^2}^{-2} \left[\int_{\mathbb{R}^2}\chi_{R/2}(z)  (\delta_h q(x) - \delta_h q(x - z)) dz\right]^{2}.\label{z1}
	\end{align}
Next, we compute
	\begin{align*}
		&\int_{\mathbb{R}^2}\chi_{R/2}(z)  (\delta_h q(x) - \delta_h q(x - z)) dz= \omega(|h|) (R/2)^2||\chi||_{L^1}-\int_{\mathbb{R}^2}\delta_h q(x - z) \chi_{R/2}(z) dz \\&\quad\quad\quad\quad\quad= \omega(|h|) (R/2)^2||\chi||_{L^1}-\int_{\mathbb{R}^2} (q(x - z) - q(x)) (\chi_{R/2}(z + h) - \chi_{R/2}(z)) dz,
	\end{align*}
which implies
	\begin{align*}
		\int_{\mathbb{R}^2}\chi_{R/2}(z)  (\delta_h q(x) - \delta_h q(x - z)) dz&\geq  \omega(|h|) (R/2)^2||\chi||_{L^1}- \omega(|h|+R)\int_{\mathbb{R}^2} |\chi_{R/2}(z + h) - \chi_{R/2}(z)| dz\\&\geq  \omega(|h|) (R/2)^2||\chi||_{L^1}- 2R|h|\omega(|h|+R)||\na \chi||_{L^1}.
	\end{align*}
Taking $R=A|h|$ with $A=(10+||\na \chi||_{L^1}/||\chi||_{L^1})^{100}$ and using \eqref{growth}, we obtain
	\begin{align*}
		\int_{\mathbb{R}^2}\chi_{R/2}(z)  (\delta_h q(x) - \delta_h q(x - z)) dz&\geq  \omega(|h|) (R/2)^2||\chi||_{L^1}- 2R|h|\omega(|h|+R)||\na \chi||_{L^1}\\&\geq  |h|^2\omega(|h|)\left( (A/2)^2||\chi||_{L^1}- {2}A(1+A)^{1/4}||\na \chi||_{L^1}\right)
		\\&\geq \frac{1}{8}|h|^2\omega(|h|) A^2||\chi||_{L^1}.
	\end{align*}
Combining this estimate with \eqref{z1} proves the result.
\end{proof}

\begin{proposition} \label{velocitycontact}
Let $\omega$ be a modulus of continuity satisfying \eqref{growth}, and let $q$ be a real-valued smooth periodic zero-mean function obeying $\omega$. Then the following statements hold.
\begin{enumerate}
\item[(a)] For every integer $j \ge 0$, 
\be \label{blockmodulus}
\|\Delta_j q\|_{L^{\infty}} \le C_b\, \omega(2^{-j}), 
\quad \text{and} \quad 
\|\Delta_{-1} q\|_{L^{\infty}} \le C_b\, \omega(1).
\ee 
\item[(b)] Let $M > 0$ be such that $\|q\|_{L^{\infty}} \le M$. Let $x \in \TT^2$ and $h \in \mathbb{R}^2$ with $0 < |h| \le 2^{-10}$, and suppose that 
\be 
|\delta_h q(x)| = \omega(|h|) 
\ee 
and that $\omega$ is differentiable at $|h|$. Let $J \ge 0$ be the integer obeying $2^{-J-1} < |h| \le 2^{-J}$. Then the velocity $u = -\PP(qRq)$ obeys 
\be \label{velocitycontactest}
|\delta_h u(x)| \le C_v \left(M + \sum\limits_{j = -1}^{J} \|\Delta_j q\|_{L^{\infty}} \right) \left(\omega(|h|) + \sqrt{|h| D[\delta_h q](x)} \right).
\ee 
\end{enumerate}
Here $C_b$ and $C_v$ are positive constants depending only on the Littlewood--Paley cutoffs and on the kernel $K$;  in particular, they do not depend on $\omega$, $q$, $M$, $x$, or $h$.
\end{proposition}

\begin{proof} The proof is divided into several steps. Step 1 proves (a), while Steps 2--10 prove (b).

\smallskip\noindent
{\bf{Step 1.}} We prove (a). Let $j \ge 0$. In view of \eqref{eq:LP-increment} and \eqref{obeys}, we have 
\begin{equation}
	|\Delta_j q(y)| \le C \int_{\TT^2} \Phi_j(z) |\delta_z q(y)| dz \le C \int_{\TT^2} \Phi_j(z) \omega(|z|) dz,~~\forall y \in \TT^2\label{z2}
\end{equation}
By the monotonicity of $\omega$ and \eqref{growth}, we have
\begin{align*}
\omega(|z|) \leq  \max\{1,|z|2^{j}\}^{\frac{1}{4}} \omega(2^{-j}).
\end{align*}
Substituting this estimate into \eqref{z2} and using the moment bound \eqref{moment} gives the first bound in \eqref{blockmodulus}. The second bound in \eqref{blockmodulus} follows from $\|\Delta_{-1} q\|_{L^{\infty}} \le 5 \|q\|_{L^{\infty}}$ and the zero-mean condition $\int q=0$.

\smallskip\noindent
{\bf{Step 2.}} We now assume the hypotheses of (b). These give $J \ge 10$ and $\omega(|h|) \le 2M$. We first establish the following two estimates:
\be \label{lowweighted}
|h| \sum\limits_{j = -1}^{J} 2^{j} \|\Delta_j q\|_{L^{\infty}} \le C \omega(|h|),
\ee 
\be \label{highflat}
\|\Delta_j q\|_{L^{\infty}} \le C \omega(|h|) \quad \text{for every integer} \ j \ge J - 3.
\ee 
 To prove \eqref{lowweighted}, first let $0 \le j \le J$. Then $2^{-j} \ge 2^{-J} \ge |h|$, and \eqref{blockmodulus} together with \eqref{growth} applied with $\rho_1 = |h|$ and $\rho_2 = 2^{-j}$ gives 
\be 
\|\Delta_j q\|_{L^{\infty}} \le C_b\, \omega(2^{-j}) \le C_b \left(\frac{2^{-j}}{|h|}\right)^{\frac{1}{4}} \omega(|h|), 
\quad \text{and hence} \quad 
|h| 2^j \|\Delta_j q\|_{L^{\infty}} \le C_b (|h| 2^j)^{\frac{3}{4}} \omega(|h|).
\ee 
Summing the resulting geometric series and using $|h| 2^J \le 1$, we obtain
\begin{align*}
	|h| \sum\limits_{j = 0}^{J} 2^{j} \|\Delta_j q\|_{L^{\infty}} \leq \sum\limits_{j = 0}^{J} C_b (|h| 2^j)^{\frac{3}{4}}\omega(|h|) \leq   \frac{C_b(|h| 2^J)^{\frac{3}{4}}}{1 - 2^{-3/4}} \omega(|h|)\le \frac{C_b \omega(|h|)}{1 - 2^{-3/4}}.
\end{align*}
For $j = -1$, \eqref{blockmodulus} and \eqref{growth} similarly give
\be 
|h| \|\Delta_{-1} q\|_{L^{\infty}} \le C_b\, \omega(|h|).
\ee 
 Combining these estimates proves \eqref{lowweighted}.
For any $j \ge J - 3$, the monotonicity of the modulus and \eqref{growth} give $\omega(2^{-j}) \lesssim \omega(|h|)$. Combining this with \eqref{blockmodulus} proves \eqref{highflat}. \\
\smallskip\noindent
{\bf{Step 3.}}  We show that for every integer $j \ge -1$, 
\be \label{incamp}
\|\Delta_j \delta_h q\|_{L^{\infty}} \le C \min\left\{\omega(|h|), |h| 2^{j} \|\Delta_j q\|_{L^{\infty}} \right\},
\ee 
and that for every integer $n > J$, 
\begin{align}
	\label{incsum}&	\sum\limits_{j = -1}^{n} \|\Delta_j \delta_h q\|_{L^{\infty}} \le C \omega(|h|) ( n - J),\\&
	 \label{chargesum}
	\sum\limits_{j = -1}^{n} \|\Delta_j q\|_{L^{\infty}} \le \sum\limits_{j = -1}^{J} \|\Delta_j q\|_{L^{\infty}} + C \omega(|h|) (n - J).
\end{align}
The boundedness of the dyadic projections and the modulus bound give $\|\Delta_j \delta_h q\|_{L^{\infty}}\leq C \|\delta_h q\|_{L^{\infty}}\le C' \omega(|h|)$. Bernstein's inequality \eqref{eq:Bernstein} also gives
\be 
|\delta_h \Delta_j q(y)| \le |h| \int_{0}^{1} |\nabla \Delta_j q(y + \theta h)| d\theta \le C |h| 2^{\max\{j, 0\}} \|\Delta_j q\|_{L^{\infty}}.
\ee 
Combining the two bounds proves \eqref{incamp}. Now let $n > J$. We split the sum at the contact index. For $-1 \le j \le J$, we use the second bound in \eqref{incamp} together with \eqref{lowweighted}. For $J < j \le n$, we use the first bound in \eqref{incamp}. This gives
\begin{equation*}
	\sum\limits_{j = -1}^{n} \|\Delta_j \delta_h q\|_{L^{\infty}} \le C |h| \sum\limits_{j = -1}^{J} 2^{\max\{j, 0\}} \|\Delta_j q\|_{L^{\infty}} + C \omega(|h|)(n - J) \le C' \omega(|h|)( n - J),
\end{equation*}
which proves \eqref{incsum}. Finally, summing \eqref{highflat} over the remaining blocks gives \eqref{chargesum}.

\smallskip\noindent
{\bf{Step 4.}} It suffices to consider the case $\delta_h q(x) = \omega(|h|) > 0$. We first show that, for every $z \in \mathbb{R}^2$,
\be \label{avggeom}
\left|\frac{q(x + z + h) + q(x + z)}{2} - \frac{q(x + h) + q(x)}{2} \right| \le \frac{1}{2} \left(\omega(|h|) - \delta_h q(x + z) \right) + \omega'(|h|) |z|.
\ee 
Indeed, by \eqref{obeys}, the monotonicity of $\omega$, and the concavity bound \eqref{concave}, we have 
\begin{equation}\label{z3}
	q(x + h + z) - q(x + h) = \left(q(x + h + z) - q(x)\right) - \delta_h q(x) \le \omega(|h + z|) - \omega(|h|) 
	\le \omega'(|h|) |z|,
\end{equation}
and 
\begin{align}\label{z4}
	q(x + z) - q(x) = \delta_h q(x) - \left(q(x + h) - q(x + z)\right) \ge \omega(|h|) - \omega(|h - z|) \ge -\omega'(|h|) |z|.
\end{align}
We also have the identity
\be 
\frac{1}{2}\left(q(x + h + z) - q(x + h)\right) - \frac{1}{2}\left(q(x + z) - q(x)\right) = \frac{1}{2}(\delta_h q(x + z) - \omega(|h|)),
\ee 
which, together with \eqref{z3} and \eqref{z4}, gives \eqref{avggeom}.

We next estimate local averages of the dyadic blocks. Let $j \ge 0$. We claim that
\be \label{avgloc}
\left(\Phi_j * \left|\frac{\Delta_j q(\cdot + h) + \Delta_j q(\cdot)}{2}\right| \right)(x) \le C 2^{-\frac{j}{2}} \sqrt{D[\delta_h q](x)} + C 2^{-j} \omega'(|h|),
\ee 
and 
\be \label{incloc}
(\Phi_j * |\Delta_j \delta_h q|)(x) \le C 2^{-\frac{j}{2}} \sqrt{D[\delta_h q](x)}.
\ee 
Indeed, the first inequality in \eqref{localaverage}, with $m = k = j$, gives
\be 
\left(\Phi_j * \left|\frac{\Delta_j q(\cdot + h) + \Delta_j q(\cdot)}{2}\right| \right)(x) 
\le C \int_{\TT^2} \Phi_j(z) \left|\frac{q(x - z + h) + q(x - z)}{2} - \frac{q(x + h) + q(x)}{2} \right| dz.
\ee 
We apply \eqref{avggeom} with $z$ replaced by $-z$. Since $\omega(|h|) = \delta_h q(x)$, we have $\frac{1}{2}(\omega(|h|) - \delta_h q(x - z)) \le \frac{1}{2}|\delta_h q(x - z) - \delta_h q(x)|$, and therefore 
\be 
\left(\Phi_j * \left|\frac{\Delta_j q(\cdot + h) + \Delta_j q(\cdot)}{2}\right| \right)(x) 
\le C \int_{\TT^2} \Phi_j(z) |\delta_h q(x - z) - \delta_h q(x)| dz + C \omega'(|h|) \int_{\TT^2} |z| \Phi_j(z) dz.
\ee 
Applying the second inequality in \eqref{localaverage} with $g = \delta_h q$ and $m = j$, and using the moment bound \eqref{moment} with $\gamma = 1$, we obtain \eqref{avgloc}. Finally, \eqref{incloc} follows from \eqref{localaverage} with $g = \delta_h q$ and $m = k = j$.

\smallskip\noindent
{\bf{Step 5.}} We decompose the velocity increment as follows:
\be \label{decomp}
\delta_h u = \delta_h \mathcal{B}(S_{J+1} q, S_{J+1} q) + 2 \sum\limits_{\max\{j, k\} > J} \mathcal{B}\left(\frac{\Delta_j q(\cdot + h) + \Delta_j q(\cdot)}{2}, \Delta_k \delta_h q \right),
\ee 
where the sum runs over integers $j, k \ge -1$, and $S_{J+1} q = \sum_{j = -1}^{J} \Delta_j q$ by \eqref{eq:Sj-def}. \\
The expansion $q = \sum_{j \ge -1} \Delta_j q$ converges in $H^2(\TT^2)$. By the continuity of $\mathcal{B}$ from $H^2(\TT^2) \times H^2(\TT^2)$ to $H^2(\TT^2) \subset L^{\infty}(\TT^2)$, we have $u = \mathcal{B}(q, q) = \sum_{j, k \ge -1} \mathcal{B}(\Delta_j q, \Delta_k q)$. The corresponding expansion for $u(\cdot + h)$ follows because $\mathcal{B}$ commutes with translations. Subtracting these two expansions gives
\be 
\delta_h u = \sum\limits_{j, k \ge -1} \delta_h \mathcal{B}(\Delta_j q, \Delta_k q).
\ee Next, for any smooth functions $f, g \in L^1(\TT^2)$, bilinearity and commutation with translations give
\be \label{bilinearinc}
\delta_h \mathcal{B}(f, g) = \mathcal{B}(f(\cdot + h), g(\cdot + h)) - \mathcal{B}(f, g) = \mathcal{B}\left(\frac{f(\cdot + h) + f}{2}, \delta_h g \right) + \mathcal{B}\left(\delta_h f, \frac{g(\cdot + h) + g}{2} \right).
\ee  We apply \eqref{bilinearinc} with $f = \Delta_j q$ and $g = \Delta_k q$ to the pairs with $\max\left\{j, k\right\} > J$, and use $\delta_h \Delta_k q = \Delta_k \delta_h q$. The remaining pairs, with $j, k \le J$, combine into $\delta_h \mathcal{B}(S_{J+1} q, S_{J+1} q)$.  The symmetry of $\mathcal{B}$ and a relabeling of the indices give
\be 
\sum\limits_{\max\{j, k\} > J} \mathcal{B}\left(\Delta_j \delta_h q, \frac{\Delta_k q(\cdot + h) + \Delta_k q(\cdot)}{2} \right) 
= \sum\limits_{\max\{j, k\} > J} \mathcal{B}\left(\frac{\Delta_j q(\cdot + h) + \Delta_j q(\cdot)}{2}, \Delta_k \delta_h q \right).
\ee 
Thus the two contributions in \eqref{bilinearinc} give equal sums. Combining them gives  \eqref{decomp}.  \\
\smallskip\noindent
{\bf{Step 6.}} We estimate the low-low interaction and prove that
\be \label{lowlow}
|\delta_h \mathcal{B}(S_{J+1} q, S_{J+1} q)(x)| \le C \left(\sum\limits_{j = -1}^{J} \|\Delta_j q\|_{L^{\infty}} \right) \omega(|h|).
\ee Let $-1 \le j, k \le J$ and set $L = \max\left\{j, k, 0\right\}$. By \eqref{eq:LP-support}, the Fourier coefficients of $\Delta_j q$ and $\Delta_k q$ are supported in the ball of radius $\frac{8}{3} 2^{L}$. Hence those of $\mathcal{B}(\Delta_j q, \Delta_k q)$ are supported in the ball of radius $6 \cdot 2^{L}$. It follows that $\mathcal{B}(\Delta_j q, \Delta_k q) = \chi(2^{-L-3}D)\mathcal{B}(\Delta_j q, \Delta_k q)$. Applying Proposition \ref{kernelprop} (a) with the symbols $\xi \mapsto i\xi_l \chi(2^{-3}\xi)$, $l = 1, 2$, gives the Bernstein inequality $\|\nabla \mathcal{B}(\Delta_j q, \Delta_k q)\|_{L^{\infty}} \le C 2^{L} \|\mathcal{B}(\Delta_j q, \Delta_k q)\|_{L^{\infty}}$. Combining this with the second bound in \eqref{eq:HHL-sum}, we obtain
\be 
\|\nabla \mathcal{B}(\Delta_j q, \Delta_k q)\|_{L^{\infty}} \le C 2^{\max\{k,j\}} \|\Delta_j q\|_{L^{\infty}} \|\Delta_k q\|_{L^{\infty}}.
\ee Applying the mean value theorem to each dyadic term and summing over the indices, we obtain
\begin{equation*}
	|\delta_h \mathcal{B}(S_{J+1} q, S_{J+1} q)(x)| \le |h| \sum\limits_{j, k = -1}^{J} \|\nabla \mathcal{B}(\Delta_j q, \Delta_k q)\|_{L^{\infty}} \le 2C |h| \left(\sum\limits_{j = -1}^{J} \|\Delta_j q\|_{L^{\infty}} \right) \left(\sum\limits_{k = -1}^{J} 2^{k} \|\Delta_k q\|_{L^{\infty}} \right),
\end{equation*}
 and \eqref{lowweighted} completes the proof of \eqref{lowlow}.

\smallskip\noindent
{\bf{Step 7.}} We estimate the regular terms with $k \ge j$. In this range, $\max\left\{j, k\right\} = k > J$. We show that 
\be \label{reg1}
\sum\limits_{k > J} \sum\limits_{j = -1}^{k} \left|\mathcal{R}_{jk}\left(\frac{\Delta_j q(\cdot + h) + \Delta_j q(\cdot)}{2}, \Delta_k \delta_h q \right)(x)\right| 
\le C \left(M + \sum\limits_{j = -1}^{J} \|\Delta_j q\|_{L^{\infty}} \right) \sqrt{|h| D[\delta_h q](x)}.
\ee 
Indeed, by \eqref{regA} and  \eqref{incloc}, we have 
\be 
\left|\mathcal{R}_{jk}\left(\frac{\Delta_j q(\cdot + h) + \Delta_j q(\cdot)}{2}, \Delta_k \delta_h q \right)(x)\right| 
\le C \|\Delta_j q\|_{L^{\infty}} (\Phi_k * |\Delta_k \delta_h q|)(x) 
\le C 2^{-\frac{k}{2}} \|\Delta_j q\|_{L^{\infty}} \sqrt{D[\delta_h q](x)}.
\ee 
Summing over $-1 \le j \le k$ and using \eqref{chargesum} with $n = k$, we obtain 
\be 
\begin{aligned}
\sum\limits_{k > J} \sum\limits_{j = -1}^{k} \left|\mathcal{R}_{jk}\left(\frac{\Delta_j q(\cdot + h) + \Delta_j q(\cdot)}{2}, \Delta_k \delta_h q \right)(x)\right| &\le C \sqrt{D[\delta_h q](x)} \sum\limits_{k > J} 2^{-\frac{k}{2}} \left(\sum\limits_{j = -1}^{J} \|\Delta_j q\|_{L^{\infty}} + \omega(|h|)(k - J) \right)
\\&\le C \sqrt{D[\delta_h q](x)}\, 2^{-\frac{J}{2}} \left(\sum\limits_{j = -1}^{J} \|\Delta_j q\|_{L^{\infty}} + \omega(|h|) \right),
\end{aligned}
\ee 
where we used $\sum_{k > J} 2^{-\frac{k}{2}} (1 + k - J)  \le C 2^{-\frac{J}{2}}$. Since $2^{-J} < 2|h|$ and $\omega(|h|) \le 2M$, this gives \eqref{reg1}.

\smallskip\noindent
{\bf{Step 8.}} We estimate the regular terms with $j > k$. In this range, $\max\left\{j, k\right\} = j > J$. We show that 
\be \label{reg2}
\sum\limits_{j > J} \sum\limits_{k = -1}^{j - 1} \left|\mathcal{R}_{jk}\left(\frac{\Delta_j q(\cdot + h) + \Delta_j q(\cdot)}{2}, \Delta_k \delta_h q \right)(x)\right| 
\le C \omega(|h|) \left(\sqrt{|h| D[\delta_h q](x)} + \omega(|h|) \right).
\ee Indeed, by \eqref{regB} and \eqref{avgloc}, we have 
\be 
\left|\mathcal{R}_{jk}\left(\frac{\Delta_j q(\cdot + h) + \Delta_j q(\cdot)}{2}, \Delta_k \delta_h q \right)(x)\right| 
\le C \|\Delta_k \delta_h q\|_{L^{\infty}} \left(2^{-\frac{j}{2}} \sqrt{D[\delta_h q](x)} + 2^{-j} \omega'(|h|) \right).
\ee 
Summing over $-1 \le k \le j - 1$ and using \eqref{incsum} with $n = j$, we obtain 
\be 
\begin{aligned}
&\sum\limits_{j > J} \sum\limits_{k = -1}^{j - 1} \left|\mathcal{R}_{jk}\left(\frac{\Delta_j q(\cdot + h) + \Delta_j q(\cdot)}{2}, \Delta_k \delta_h q \right)(x)\right| 
\\&\le C \omega(|h|) \sum\limits_{j > J} (1 + j - J) \left(2^{-\frac{j}{2}} \sqrt{D[\delta_h q](x)} + 2^{-j} \omega'(|h|) \right)
\le C \omega(|h|) \left(2^{-\frac{J}{2}} \sqrt{D[\delta_h q](x)} + 2^{-J} \omega'(|h|) \right).
\end{aligned}
\ee 
Since $2^{-J} < 2|h|$ and $|h| \omega'(|h|) \le \omega(|h|)$ by \eqref{concave}, this gives \eqref{reg2}.

\smallskip\noindent
{\bf{Step 9.}} We estimate the high-high-to-low terms. We show that 
\be \label{hhlsum}
\sum\limits_{\max\{j, k\} > J} \left|\mathcal{H}_{jk}\left(\frac{\Delta_j q(\cdot + h) + \Delta_j q(\cdot)}{2}, \Delta_k \delta_h q \right)(x)\right| 
\le C \omega(|h|) \sqrt{|h| D[\delta_h q](x)}.
\ee 
By \eqref{eq:H-def}, $\mathcal{H}_{jk}$ vanishes unless $j \ge 5$ and $|j - k| \le 4$. If, in addition, $\max\left\{j, k\right\} > J$, then $j \ge J - 3$. For such pairs, \eqref{hhl} gives 
\be 
\left|\mathcal{H}_{jk}\left(\frac{\Delta_j q(\cdot + h) + \Delta_j q(\cdot)}{2}, \Delta_k \delta_h q \right)(x)\right| \le C 2^{-\frac{j}{2}} \|\Delta_j q\|_{L^{\infty}} \sqrt{D[\delta_h q](x)}.
\ee 
For each $j$, there are at most nine values of $k$ with $|j - k| \le 4$. Summing over $j \ge J - 3$ and using \eqref{highflat}, we obtain 
\be 
\begin{aligned}
\sum\limits_{\max\{j, k\} > J} \left|\mathcal{H}_{jk}\left(\frac{\Delta_j q(\cdot + h) + \Delta_j q(\cdot)}{2}, \Delta_k \delta_h q \right)(x)\right| 
&\le C \omega(|h|) \sqrt{D[\delta_h q](x)} \sum\limits_{j \ge J - 3} 2^{-\frac{j}{2}} 
\\&\le C \omega(|h|) 2^{-\frac{J}{2}} \sqrt{D[\delta_h q](x)},
\end{aligned}
\ee 
and $2^{-J} < 2|h|$ gives \eqref{hhlsum}.

\smallskip\noindent
{\bf{Step 10.}} We conclude. Inserting \eqref{lowlow}, \eqref{reg1}, \eqref{reg2}, and \eqref{hhlsum} into the decomposition \eqref{decomp} evaluated at $x$, and using $\omega(|h|) \le 2M$, we obtain 
\be 
\begin{aligned}
|\delta_h u(x)| 
&\le C \left(\sum\limits_{j = -1}^{J} \|\Delta_j q\|_{L^{\infty}} \right) \omega(|h|) + C \left(M + \sum\limits_{j = -1}^{J} \|\Delta_j q\|_{L^{\infty}} \right) \sqrt{|h| D[\delta_h q](x)} 
\\&\quad+ C \omega(|h|) \left(\sqrt{|h| D[\delta_h q](x)} + \omega(|h|) \right)
\\&\le C_v \left(M + \sum\limits_{j = -1}^{J} \|\Delta_j q\|_{L^{\infty}} \right) \left(\omega(|h|) + \sqrt{|h| D[\delta_h q](x)} \right),
\end{aligned}
\ee 
which is \eqref{velocitycontactest}. This completes the proof of Proposition \ref{velocitycontact}.
\end{proof}

We now combine Propositions \ref{dissipationprop} and \ref{velocitycontact} into a first-contact criterion for the evolution. Here and below, $q$ is the maximal smooth solution of \eqref{eq:main} on $[0, T_*)$ provided by the local theory recalled in Section \ref{sec:prelim}.

\begin{proposition} \label{firstcontactprop}
Let $q_0 \in C^{\infty}(\TT^2)$ be real-valued, have zero mean, and not be identically zero, and let $q$ be the maximal smooth solution of \eqref{eq:main} on $[0, T_*)$ with initial datum $q_0$. Let $0 < \ell \le 2^{-10}$, and let $\omega$ be a modulus of continuity satisfying \eqref{growth} such that $\omega$ is continuously differentiable on $(0, \ell)$, $\omega(\rho) = 4\|q_0\|_{L^{\infty}}$ for all $\rho \ge \ell$, and $\rho/\omega(\rho) \to 0$ as $\rho \to 0^+$. Suppose that 
\be \label{initialdomination}
|\delta_h q_0(x)| \le \frac{1}{2} \omega(|h|), \quad x \in \TT^2, \ h \in \mathbb{R}^2.
\ee 
There exists a positive constant $\varepsilon_0$, depending only on the constants $C_v$ in Proposition \ref{velocitycontact} and $c_d$ in Proposition \ref{dissipationprop}, with the following property. If 
\be \label{smallcoefficient}
\rho\, \omega'(\rho) \left(\|q_0\|_{L^{\infty}} + \sum\limits_{j = -1}^{J_{\rho}} \|\Delta_j q(t)\|_{L^{\infty}} \right) \le \varepsilon_0
\ee 
for all $t \in [0, T_*)$ and all $\rho \in (0, \ell)$, where $J_{\rho} \ge 0$ denotes the integer obeying $2^{-J_{\rho} - 1} < \rho \le 2^{-J_{\rho}}$, then 
\be \label{modpreserved}
|q(x + h, t) - q(x, t)| \le \omega(|h|), \quad x \in \TT^2, \ h \in \mathbb{R}^2, \ t \in [0, T_*).
\ee 
\end{proposition}

\begin{proof} We set $\varepsilon_0 = \left(2C_v (c_d^{-1} + c_d^{-1/2})\right)^{-1}$. The proof is divided into four steps.

\smallskip\noindent
{\bf{Step 1.}} We reduce \eqref{modpreserved} to increments $0 < |h| < \ell$ and introduce the function $W$. By the maximum principle \eqref{eq:max-principle}, we have $|q(x + h, t) - q(x, t)| \le 2\|q(t)\|_{L^{\infty}} \le 2\|q_0\|_{L^{\infty}} < 4\|q_0\|_{L^{\infty}} = \omega(|h|)$ whenever $|h| \ge \ell$; note that $\|q_0\|_{L^{\infty}} > 0$. Therefore \eqref{modpreserved} can fail only for $0 < |h| < \ell$. For $x \in \TT^2$, $h \in \mathbb{R}^2$ with $|h| \le \ell$, and $t \in [0, T_*)$, we define 
\be \label{Wdef}
W(x, h, t) = \frac{|q(x + h, t) - q(x, t)|^2}{\omega(|h|)^2} \quad (h \neq 0), \qquad W(x, 0, t) = 0.
\ee 
Then \eqref{modpreserved} is equivalent to the statement that $W(x, h, t) \le 1$ for all $x \in \TT^2$, $|h| \le \ell$, and $t \in [0, T_*)$. By \eqref{initialdomination}, we have 
\be \label{Winitial}
W(x, h, 0) \le \frac{1}{4}, \quad x \in \TT^2, \ |h| \le \ell.
\ee 
Suppose, for contradiction, that \eqref{modpreserved} fails at some time $t_1 \in (0, T_*)$. As in \cite{CTV}, the function $W$ is continuous on the compact set $\TT^2 \times \left\{|h| \le \ell\right\} \times [0, t_1]$. Consequently, the function $t \mapsto \max_{x \in \TT^2, |h| \le \ell} W(x, h, t)$ is continuous on $[0, t_1]$. Moreover, $W$ is continuously differentiable with respect to $(x, h, t)$ on the set where $0 < |h| < \ell$, since $q$ is smooth, $\omega$ is continuously differentiable on $(0, \ell)$, and $h \mapsto |h|$ is smooth away from the origin. 

\smallskip\noindent
{\bf{Step 2.}} We locate a first contact. The set $\left\{t \in [0, t_1] : \max_{x \in \TT^2, |h| \le \ell} W(x, h, t) \ge 1\right\}$ is nonempty, because it contains $t_1$, and closed, by the continuity established in Step 1. We denote by $t_0$ its smallest element. By \eqref{Winitial}, we have $t_0 > 0$. By the definition of $t_0$ and continuity, 
\be \label{firstcontact}
\max_{x \in \TT^2, |h| \le \ell} W(x, h, t_0) = 1, \quad \text{and} \quad W(x, h, t) < 1 \ \text{for all} \ x \in \TT^2, \ |h| \le \ell, \ 0 \le t < t_0.
\ee 
By compactness, there exists a pair $(x_0, h_0)$ with $|h_0| \le \ell$ such that $W(x_0, h_0, t_0) = 1$. Since $W(x,0,t)=0$ and Step 1 gives $W(x,h,t)\le\frac14$ for $|h|=\ell$, we have $0<|h_0|<\ell\le2^{-10}$ and 
\be \label{saturation}
|\delta_{h_0} q(x_0, t_0)| = \omega(|h_0|) > 0.
\ee 
Moreover, \eqref{firstcontact} and Step 1 show that $q(\cdot, t_0)$ obeys $\omega$. Since $t \mapsto W(x_0, h_0, t)$ is differentiable, is strictly less than $1$ for $0 \le t < t_0$, and equals $1$ at $t = t_0$, we have 
\be \label{Wtimederivative}
\partial_t W(x_0, h_0, t_0) \ge 0.
\ee 
We shall show that $\partial_t W(x_0, h_0, t_0) < 0$, which is the desired contradiction.
As in \cite{CV}, we have 
\be \label{diffeq}
\partial_t \delta_h q + u(x, t) \cdot \nabla_x \delta_h q + \delta_h u(x, t) \cdot \nabla_h \delta_h q + \Lambda \delta_h q = 0.
\ee 

\smallskip\noindent
{\bf{Step 3.}} We derive an upper bound for the time derivative of $W$ at the contact point. We show that 
\be \label{Wbound}
\omega(|h_0|)^2\, \partial_t W(x_0, h_0, t_0) \le 2\omega'(|h_0|)\, \omega(|h_0|)\, |\delta_{h_0} u(x_0, t_0)| - 2D[\delta_{h_0} q(\cdot, t_0)](x_0).
\ee 
The function $W(\cdot, \cdot, t_0)$ attains its maximum over $\TT^2 \times \left\{|h| \le \ell\right\}$ at $(x_0, h_0)$, where $0 < |h_0| < \ell$. Since $W(\cdot, \cdot, t_0)$ is continuously differentiable near this interior point, the gradients of $W$ with respect to $x$ and $h$ vanish at $(x_0, h_0, t_0)$. Differentiating \eqref{Wdef}, we obtain 
\be \label{gradx}
\delta_{h_0} q(x_0, t_0) \nabla_x \delta_{h_0} q(x_0, t_0) = 0
\ee 
and 
\be \label{gradh}
\delta_{h_0} q(x_0, t_0) \nabla_h \delta_{h_0} q(x_0, t_0) = |\delta_{h_0} q(x_0, t_0)|^2 \frac{\omega'(|h_0|)}{\omega(|h_0|)} \frac{h_0}{|h_0|} = \omega(|h_0|)\, \omega'(|h_0|) \frac{h_0}{|h_0|},
\ee 
where we used $\nabla_h \left[\omega(|h|)^{-2}\right] = -2\omega(|h|)^{-3} \omega'(|h|) \frac{h}{|h|}$ and \eqref{saturation}. At this maximum point, we also have
\be \label{Lambdamax}
\Lambda \left(|\delta_{h_0} q(\cdot, t_0)|^2 \right)(x_0) \ge 0.
\ee 
 We now multiply \eqref{diffeq} by $2\delta_h q(x, t)/\omega(|h|)^2$ and evaluate the resulting identity at $(x_0, h_0, t_0)$. The term involving $u(x_0, t_0) \cdot \nabla_x \delta_{h_0} q$ vanishes by \eqref{gradx}. By \eqref{gradh}, the term involving $\delta_{h_0} u$ can be written and estimated as follows:
\be 
\frac{2\omega'(|h_0|)}{\omega(|h_0|)}\, \delta_{h_0} u(x_0, t_0) \cdot \frac{h_0}{|h_0|} \ge - \frac{2\omega'(|h_0|)}{\omega(|h_0|)} |\delta_{h_0} u(x_0, t_0)|.
\ee 
 By \eqref{eq:D-identity} and \eqref{Lambdamax}, we obtain
\be 
\delta_{h_0} q(x_0, t_0)\, \Lambda \delta_{h_0} q(\cdot, t_0)(x_0) \ge D[\delta_{h_0} q(\cdot, t_0)](x_0).
\ee 
Combining these estimates, we obtain
\be 
\partial_t W(x_0, h_0, t_0) \le \frac{2\omega'(|h_0|)}{\omega(|h_0|)} |\delta_{h_0} u(x_0, t_0)| - \frac{2}{\omega(|h_0|)^2} D[\delta_{h_0} q(\cdot, t_0)](x_0),
\ee 
and multiplying by $\omega(|h_0|)^2$ yields \eqref{Wbound}.

\smallskip\noindent
{\bf{Step 4.}} We estimate the right-hand side of \eqref{Wbound} and reach a contradiction. At time $t_0$, the function $q(\cdot, t_0)$ is real-valued, smooth, and periodic, with zero mean. It obeys $\omega$ by Step 2, and it satisfies $\|q(t_0)\|_{L^{\infty}} \le \|q_0\|_{L^{\infty}}$ by \eqref{eq:max-principle}. Moreover, $0 < |h_0| \le 2^{-10}$, \eqref{saturation} holds, and $\omega$ is differentiable at $|h_0| \in (0, \ell)$. Therefore, Proposition \ref{velocitycontact} (b), applied with $M = \|q_0\|_{L^{\infty}}$, gives 
\be 
|\delta_{h_0} u(x_0, t_0)| \le C_v \left(\|q_0\|_{L^{\infty}} + \sum\limits_{j = -1}^{J_{|h_0|}} \|\Delta_j q(t_0)\|_{L^{\infty}} \right) \left(\omega(|h_0|) + \sqrt{|h_0| D[\delta_{h_0} q(\cdot, t_0)](x_0)} \right).
\ee 
On the other hand, Proposition \ref{dissipationprop}, applied to $q(\cdot, t_0)$, gives 
\be \label{dissatcontact}
\frac{\omega(|h_0|)^2}{|h_0|} \le \frac{1}{c_d} D[\delta_{h_0} q(\cdot, t_0)](x_0), 
\quad \text{and hence} \quad 
\frac{\omega(|h_0|)}{\sqrt{|h_0|}} \le \frac{1}{\sqrt{c_d}} \sqrt{D[\delta_{h_0} q(\cdot, t_0)](x_0)}.
\ee 
Combining the last two displays with the hypothesis \eqref{smallcoefficient}, applied with $t = t_0$ and $\rho = |h_0|$, we obtain 
\be 
\begin{aligned}
&2\omega'(|h_0|)\, \omega(|h_0|)\, |\delta_{h_0} u(x_0, t_0)| 
\\&\le 2C_v\, |h_0| \omega'(|h_0|) \left(\|q_0\|_{L^{\infty}} + \sum\limits_{j = -1}^{J_{|h_0|}} \|\Delta_j q(t_0)\|_{L^{\infty}} \right) \left(\frac{\omega(|h_0|)^2}{|h_0|} + \frac{\omega(|h_0|)}{\sqrt{|h_0|}} \sqrt{D[\delta_{h_0} q(\cdot, t_0)](x_0)} \right)
\\&\le 2C_v \left(c_d^{-1} + c_d^{-1/2} \right) \varepsilon_0\, D[\delta_{h_0} q(\cdot, t_0)](x_0) 
= D[\delta_{h_0} q(\cdot, t_0)](x_0),
\end{aligned}
\ee 
by the choice of $\varepsilon_0$. Inserting this bound into \eqref{Wbound}, we deduce that 
\be 
\omega(|h_0|)^2\, \partial_t W(x_0, h_0, t_0) \le -D[\delta_{h_0} q(\cdot, t_0)](x_0) < 0,
\ee 
where the strict inequality follows from \eqref{dissatcontact} and $\omega(|h_0|) > 0$. This contradicts \eqref{Wtimederivative}. Therefore no violation of \eqref{modpreserved} can occur on $[0, T_*)$. This completes the proof of Proposition \ref{firstcontactprop}.
\end{proof}

\section{A logarithmic modulus for arbitrary amplitude} \label{sec:log}

In this section, we propagate a weak modulus of continuity using only the maximum principle and the estimates of Section \ref{sec:contact}. 

We fix once and for all a number $\ell_{\dagger} \in (0, 2^{-10}]$. We let $q_0 \in C^{\infty}(\TT^2)$ be real-valued, have zero mean, and not be identically zero, and we let $q$ be the maximal smooth solution of \eqref{eq:main} on $[0, T_*)$ with initial datum $q_0$. Since $q_0$ has zero mean and is not identically zero, it is not constant, and so $\|q_0\|_{L^{\infty}} > 0$ and $\|\nabla q_0\|_{L^{\infty}} > 0$. We set 
\be \label{params}
\ell = \min\left\{\ell_{\dagger}, \frac{2\|q_0\|_{L^{\infty}}}{\|\nabla q_0\|_{L^{\infty}}} \right\}, \qquad a = 4 + \log \frac{\sqrt{2}\pi}{\ell}.
\ee 
Then $0 < \ell \le 2^{-10}$, $a > 4$, and 
\be \label{paramprops}
\|\nabla q_0\|_{L^{\infty}}\, \ell \le 2\|q_0\|_{L^{\infty}}.
\ee 
Moreover, for $0 < \rho \le \ell$, we have the identity $a + \log(\ell/\rho) = 4 + \log(\sqrt{2}\pi/\rho)$. For $0 < \beta \le \frac{1}{4}$, we define 
\be \label{omegalog}
\omega_{\log}(\rho) = 
\begin{cases}
0, & \rho = 0, \\[2pt]
4\|q_0\|_{L^{\infty}} \left(\dfrac{a}{a + \log(\ell/\rho)}\right)^{\beta}, & 0 < \rho \le \ell, \\[8pt]
4\|q_0\|_{L^{\infty}}, & \rho \ge \ell.
\end{cases}
\ee 

\begin{theorem} \label{logtheorem}
There exists an absolute constant $b_* \in (0, \frac{1}{4}]$ such that, for the choice 
\be \label{betachoice}
\beta = \frac{b_*}{1 + \|q_0\|_{L^{\infty}}^2},
\ee 
the following statements hold.
\begin{enumerate}
\item[(i)] The maximal smooth solution obeys the modulus $\omega_{\log}$, that is, 
\be \label{logpreserved}
|q(x + h, t) - q(x, t)| \le \omega_{\log}(|h|), \quad x \in \TT^2, \ h \in \mathbb{R}^2, \ 0 \le t < T_*.
\ee 
\item[(ii)] For every $t \in [0, T_*)$ and every integer $J \ge 0$, 
\be \label{truncatedsum}
\|q_0\|_{L^{\infty}} + \sum\limits_{j = -1}^{J} \|\Delta_j q(t)\|_{L^{\infty}} \le C_1 \|q_0\|_{L^{\infty}}\, a^{\beta} (1 + J)^{1 - \beta},
\ee 
where $C_1$ is an absolute constant, uniform in $\beta \in (0, \frac{1}{4}]$.
\end{enumerate}
No smallness condition is imposed on $\|q_0\|_{L^{\infty}}$.
\end{theorem}

\begin{proof} The proof is divided into several major steps.

\smallskip\noindent
{\bf{Step 1.}} We show that $\omega_{\log}$ satisfies the structural hypotheses of Proposition \ref{firstcontactprop}, for every $0 < \beta \le \frac{1}{4}$. For $0 < \rho < \ell$, a direct calculation based on $\frac{d}{d\rho}\left(4 + \log \frac{\sqrt{2}\pi}{\rho}\right) = -\frac{1}{\rho}$ gives 
\be \label{logderivative}
\frac{\rho\, \omega_{\log}'(\rho)}{\omega_{\log}(\rho)} = \frac{\beta}{4 + \log(\sqrt{2}\pi/\rho)}, 
\qquad 
\omega_{\log}''(\rho) = \frac{\omega_{\log}'(\rho)}{\rho} \left(-1 + \frac{\beta + 1}{4 + \log(\sqrt{2}\pi/\rho)} \right).
\ee 
Since $4 + \log(\sqrt{2}\pi/\rho) > 4$ and $\beta \le \frac{1}{4}$, we have $\omega_{\log}' > 0$ and $\omega_{\log}'' < 0$ on $(0, \ell)$. The two branches in \eqref{omegalog} agree at $\rho = \ell$, the left derivative at $\ell$ is positive, and the right derivative vanishes; hence $\omega_{\log}$ is continuous, nondecreasing, and concave on $[0, \infty)$. It is continuously differentiable on $(0, \ell)$, equals $4\|q_0\|_{L^{\infty}}$ on $[\ell, \infty)$, and tends to zero at the origin. Since $\omega_{\log}$ decays only logarithmically, $\rho/\omega_{\log}(\rho) \to 0$ as $\rho \to 0^+$. As for the growth bound \eqref{growth}, let $0 < \rho_1 \le \rho_2 \le \ell$. Integrating \eqref{logderivative}, we obtain 
\be 
\log \frac{\omega_{\log}(\rho_2)}{\omega_{\log}(\rho_1)} = \int_{\rho_1}^{\rho_2} \frac{\beta}{4 + \log(\sqrt{2}\pi/\rho)} \frac{d\rho}{\rho} \le \frac{\beta}{4} \log \frac{\rho_2}{\rho_1} \le \frac{1}{4} \log \frac{\rho_2}{\rho_1}.
\ee 
If $\rho_1 \le \ell \le \rho_2$, then $\omega_{\log}(\rho_2) = \omega_{\log}(\ell) \le (\ell/\rho_1)^{\frac{1}{4}} \omega_{\log}(\rho_1) \le (\rho_2/\rho_1)^{\frac{1}{4}} \omega_{\log}(\rho_1)$, and if $\ell \le \rho_1 \le \rho_2$, then $\omega_{\log}(\rho_2) = \omega_{\log}(\rho_1)$. Thus \eqref{growth} holds. All these properties are uniform as $\beta$ decreases to zero through positive values.

\smallskip\noindent
{\bf{Step 2.}} We show that the initial datum lies strictly below the modulus, namely 
\be \label{loginitial}
|\delta_h q_0(x)| \le \frac{1}{2} \omega_{\log}(|h|), \quad x \in \TT^2, \ h \in \mathbb{R}^2.
\ee 
Let $0 < |h| \le \ell$ and put $s = \log(\ell/|h|) \ge 0$. Since $a > 4$ and $\beta \le 1$, we have $\beta \log(1 + s/a) \le \beta s/a \le s$, and thus 
\be 
\frac{|h|}{\ell} = e^{-s} \le \left(1 + \frac{s}{a}\right)^{-\beta} = \left(\frac{a}{a + \log(\ell/|h|)}\right)^{\beta}.
\ee 
Consequently, by the fundamental theorem of calculus along the segment joining $x$ to $x + h$ and by \eqref{paramprops}, 
\be 
|\delta_h q_0(x)| \le \|\nabla q_0\|_{L^{\infty}} |h| \le 2\|q_0\|_{L^{\infty}} \frac{|h|}{\ell} \le 2\|q_0\|_{L^{\infty}} \left(\frac{a}{a + \log(\ell/|h|)}\right)^{\beta} = \frac{1}{2}\omega_{\log}(|h|).
\ee 
For $|h| \ge \ell$, \eqref{loginitial} follows from $|\delta_h q_0(x)| \le 2\|q_0\|_{L^{\infty}} = \frac{1}{2}\omega_{\log}(|h|)$, and for $h = 0$ it is trivial.

\smallskip\noindent
{\bf{Step 3.}} We verify the smallness condition \eqref{smallcoefficient} and prove (i). Let $C_0 \ge 1$ be a bound for the norms of the dyadic blocks $\Delta_j$, $j \ge -1$, as operators on $L^{\infty}(\TT^2)$; such a bound exists by \eqref{eq:Kj-basic}. By the maximum principle \eqref{eq:max-principle}, we have $\|\Delta_j q(t)\|_{L^{\infty}} \le C_0 \|q_0\|_{L^{\infty}}$ for all $t \in [0, T_*)$ and $j \ge -1$. Let $\rho \in (0, \ell)$ and let $J_{\rho}$ be as in Proposition \ref{firstcontactprop}. Then 
\be 
\|q_0\|_{L^{\infty}} + \sum\limits_{j = -1}^{J_{\rho}} \|\Delta_j q(t)\|_{L^{\infty}} \le \left(1 + C_0 (J_{\rho} + 2)\right) \|q_0\|_{L^{\infty}} \le 4 C_0 (1 + J_{\rho}) \|q_0\|_{L^{\infty}}.
\ee 
Since $2^{-J_{\rho}} \ge \rho$, we have $J_{\rho} \log 2 \le \log(1/\rho)$, and therefore 
\be \label{Jrho}
1 + J_{\rho} \le \frac{\log 2 + \log(1/\rho)}{\log 2} \le \frac{1}{\log 2}\left(4 + \log \frac{\sqrt{2}\pi}{\rho}\right).
\ee 
Combining \eqref{logderivative}, $\omega_{\log}(\rho) \le 4\|q_0\|_{L^{\infty}}$, and the last two displays, we obtain 
\be 
\begin{aligned}
\rho\, \omega_{\log}'(\rho) \left(\|q_0\|_{L^{\infty}} + \sum\limits_{j = -1}^{J_{\rho}} \|\Delta_j q(t)\|_{L^{\infty}} \right) 
&\le \frac{4\beta\|q_0\|_{L^{\infty}}}{4 + \log(\sqrt{2}\pi/\rho)} \cdot \frac{4C_0 \|q_0\|_{L^{\infty}}}{\log 2} \left(4 + \log \frac{\sqrt{2}\pi}{\rho}\right) 
\\&= \frac{16 C_0}{\log 2} \beta \|q_0\|_{L^{\infty}}^2.
\end{aligned}
\ee 
By \eqref{betachoice}, the right-hand side is at most $\frac{16C_0}{\log 2} b_*$. We choose $b_* = \min\left\{\frac{1}{4}, \frac{\varepsilon_0 \log 2}{16 C_0}\right\}$, where $\varepsilon_0$ is the constant in Proposition \ref{firstcontactprop}. Then \eqref{smallcoefficient} holds for all $t \in [0, T_*)$ and $\rho \in (0, \ell)$. In view of Steps 1 and 2, Proposition \ref{firstcontactprop} applies with $\omega = \omega_{\log}$ and yields \eqref{logpreserved}.

\smallskip\noindent
{\bf{Step 4.}} We prove (ii). Let $t \in [0, T_*)$. By (i), the function $q(\cdot, t)$ obeys $\omega_{\log}$, and by Step 1, $\omega_{\log}$ satisfies \eqref{growth}. Therefore, Proposition \ref{velocitycontact} (a) gives $\|\Delta_j q(t)\|_{L^{\infty}} \le C_b\, \omega_{\log}(2^{-j})$ for $j \ge 0$. We show that 
\be \label{logblock}
\|\Delta_j q(t)\|_{L^{\infty}} \le C \|q_0\|_{L^{\infty}}\, a^{\beta} (1 + j)^{-\beta}, \quad j \ge 0.
\ee 
If $2^{-j} \le \ell$, then 
\be 
\begin{aligned}
\|\Delta_j q(t)\|_{L^{\infty}} &\le C_b\, \omega_{\log}(2^{-j}) = 4C_b \|q_0\|_{L^{\infty}} a^{\beta} \left(4 + \log(\sqrt{2}\pi) + j\log 2 \right)^{-\beta} 
\\&\le 4C_b (\log 2)^{-\frac{1}{4}} \|q_0\|_{L^{\infty}} a^{\beta} (1 + j)^{-\beta},
\end{aligned}
\ee 
where we used $4 + \log(\sqrt{2}\pi) + j \log 2 \ge (1 + j)\log 2$ and $\beta \le \frac{1}{4}$. If $2^{-j} > \ell$, then $j < \log_2(1/\ell)$, and since $a \ge 4 + \log(1/\ell)$, we have $1 + j \le 1 + \frac{\log(1/\ell)}{\log 2} \le \frac{a}{\log 2}$. In that case, the uniform boundedness of $\Delta_j$ on $L^{\infty}$ and the maximum principle give 
\be 
\|\Delta_j q(t)\|_{L^{\infty}} \le C_0 \|q_0\|_{L^{\infty}} \le C_0 \|q_0\|_{L^{\infty}} \left(\frac{a}{(1 + j)\log 2}\right)^{\beta} \le C_0 (\log 2)^{-\frac{1}{4}} \|q_0\|_{L^{\infty}} a^{\beta} (1 + j)^{-\beta}.
\ee 
This proves \eqref{logblock}. Summing \eqref{logblock} over $0 \le j \le J$ and adding $\|q_0\|_{L^{\infty}} + \|\Delta_{-1} q(t)\|_{L^{\infty}} \le (1 + C_0)\|q_0\|_{L^{\infty}} \le (1 + C_0)\|q_0\|_{L^{\infty}} a^{\beta}(1 + J)^{1 - \beta}$, which holds because $a \ge 1$ and $J \ge 0$, we obtain \eqref{truncatedsum}. The constants are uniform in $\beta \in (0, \frac{1}{4}]$. This completes the proof of Theorem \ref{logtheorem}.
\end{proof}

\section{From the logarithmic modulus to a H\"older modulus} \label{sec:holder}

The bound \eqref{truncatedsum} is an a priori estimate that holds independently of any further modulus. It allows us to propagate a power modulus whose exponent is chosen after $\beta$. In particular, the truncated dyadic sum appearing in Proposition \ref{firstcontactprop} is not estimated by means of the H\"older exponent that is being propagated. We keep the notation \eqref{params} and the choice \eqref{betachoice}.

\begin{theorem} \label{holdertheorem}
There exists an absolute constant $h_* \in (0, 1)$ such that, for the choice 
\be \label{alphachoice}
\alpha = \frac{1}{a} \min\left\{\frac{1}{4}, \left(\frac{h_*}{1 + \|q_0\|_{L^{\infty}}^2}\right)^{\frac{1}{\beta}} \right\},
\ee 
the maximal smooth solution of \eqref{eq:main} obeys 
\be \label{holderpreserved}
|q(x + h, t) - q(x, t)| \le 4\|q_0\|_{L^{\infty}} \min\left\{1, \left(\frac{|h|}{\ell}\right)^{\alpha} \right\}, \quad x \in \TT^2, \ h \in \mathbb{R}^2, \ 0 \le t < T_*.
\ee 
Moreover, 
\be \label{holderseminorm}
\sup_{0 \le t < T_*} [q(t)]_{C^{\alpha}} \le 4e\|q_0\|_{L^{\infty}}.
\ee 
The exponent $\alpha$ satisfies $0 < \alpha < \frac{1}{16}$ and depends only on $\|q_0\|_{L^{\infty}}$ and $\|\nabla q_0\|_{L^{\infty}}$.
\end{theorem}

\begin{proof} The proof is divided into several major steps.

\smallskip\noindent
{\bf{Step 1.}} We introduce the power modulus 
\be \label{omegaH}
\omega_H(\rho) = 4\|q_0\|_{L^{\infty}} \min\left\{1, \left(\frac{\rho}{\ell}\right)^{\alpha} \right\}, \quad \rho \ge 0,
\ee 
and we show that it satisfies the hypotheses of Proposition \ref{firstcontactprop}. By \eqref{alphachoice}, we have $0 < \alpha a \le \frac{1}{4}$, and since $a > 4$, we get $0 < \alpha < \frac{1}{16}$. Hence $\omega_H$ is continuous, nondecreasing, and concave (the power $\rho \mapsto \rho^{\alpha}$ is concave, the derivative jumps down to zero at $\ell$), it is continuously differentiable on $(0, \ell)$, equals $4\|q_0\|_{L^{\infty}}$ on $[\ell, \infty)$, satisfies $\rho/\omega_H(\rho) \to 0$ as $\rho \to 0^+$ because $\alpha < 1$, and satisfies \eqref{growth} because $\alpha \le \frac{1}{4}$. Moreover, for $0 < \rho < \ell$, 
\be \label{Hderivative}
\rho\, \omega_H'(\rho) = \alpha\, \omega_H(\rho) = 4\alpha \|q_0\|_{L^{\infty}} \left(\frac{\rho}{\ell}\right)^{\alpha}.
\ee 
As for the initial datum, if $|h| \le \ell$, then \eqref{paramprops} and the elementary inequality $|h|/\ell \le (|h|/\ell)^{\alpha}$ give 
\be 
|\delta_h q_0(x)| \le \|\nabla q_0\|_{L^{\infty}} |h| \le 2\|q_0\|_{L^{\infty}} \frac{|h|}{\ell} \le 2\|q_0\|_{L^{\infty}} \left(\frac{|h|}{\ell}\right)^{\alpha} = \frac{1}{2}\omega_H(|h|),
\ee 
and if $|h| \ge \ell$, then $|\delta_h q_0(x)| \le 2\|q_0\|_{L^{\infty}} = \frac{1}{2}\omega_H(|h|)$. Thus \eqref{initialdomination} holds with $\omega = \omega_H$.

\smallskip\noindent
{\bf{Step 2.}} We bound the coefficient in \eqref{smallcoefficient} using Theorem \ref{logtheorem}. Let $t \in [0, T_*)$ and $\rho \in (0, \ell)$, and let $J_{\rho}$ be as in Proposition \ref{firstcontactprop}. We show that 
\be \label{Hcoefficient}
\rho\, \omega_H'(\rho) \left(\|q_0\|_{L^{\infty}} + \sum\limits_{j = -1}^{J_{\rho}} \|\Delta_j q(t)\|_{L^{\infty}} \right) \le C \|q_0\|_{L^{\infty}}^2 (\alpha a)^{\beta}
\ee 
with an absolute constant $C$. Indeed, by \eqref{truncatedsum} with $J = J_{\rho}$ and by \eqref{Jrho}, we have 
\be 
\|q_0\|_{L^{\infty}} + \sum\limits_{j = -1}^{J_{\rho}} \|\Delta_j q(t)\|_{L^{\infty}} \le C_1 \|q_0\|_{L^{\infty}}\, a^{\beta} (1 + J_{\rho})^{1 - \beta} \le \frac{C_1}{\log 2} \|q_0\|_{L^{\infty}}\, a^{\beta} \left(4 + \log \frac{\sqrt{2}\pi}{\rho}\right)^{1 - \beta}.
\ee 
On the other hand, using the identity $\log(\ell/\rho) = \left(4 + \log(\sqrt{2}\pi/\rho)\right) - a$, we write 
\be 
\left(\frac{\rho}{\ell}\right)^{\alpha} = \exp\left(-\alpha \log\frac{\ell}{\rho}\right) = e^{\alpha a} \exp\left(-\alpha \left(4 + \log\frac{\sqrt{2}\pi}{\rho}\right)\right).
\ee 
Multiplying the last two displays and using \eqref{Hderivative}, we obtain 
\be 
\begin{aligned}
&\rho\, \omega_H'(\rho) \left(\|q_0\|_{L^{\infty}} + \sum\limits_{j = -1}^{J_{\rho}} \|\Delta_j q(t)\|_{L^{\infty}} \right)
\\&\le \frac{4 C_1}{\log 2} \|q_0\|_{L^{\infty}}^2\, \alpha\, a^{\beta} \left(4 + \log \frac{\sqrt{2}\pi}{\rho}\right)^{1 - \beta} e^{\alpha a} \exp\left(-\alpha \left(4 + \log\frac{\sqrt{2}\pi}{\rho}\right)\right)
\\&= \frac{4 C_1}{\log 2} \|q_0\|_{L^{\infty}}^2 (\alpha a)^{\beta} e^{\alpha a} \left[\alpha \left(4 + \log \frac{\sqrt{2}\pi}{\rho}\right)\right]^{1 - \beta} \exp\left(-\alpha\left(4 + \log\frac{\sqrt{2}\pi}{\rho}\right)\right).
\end{aligned}
\ee 
Since $\alpha a \le \frac{1}{4}$, we have $e^{\alpha a} \le e^{\frac{1}{4}}$, and since $0 < \beta \le \frac{1}{4}$, we have 
\be 
\sup_{y > 0} y^{1 - \beta} e^{-y} = \left(\frac{1 - \beta}{e}\right)^{1 - \beta} \le 1.
\ee 
This proves \eqref{Hcoefficient} with $C = 4e^{\frac{1}{4}} C_1/\log 2$, which is uniform in $\beta \in (0, \frac{1}{4}]$.

\smallskip\noindent
{\bf{Step 3.}} We choose $h_*$ and prove \eqref{holderpreserved}. By \eqref{alphachoice}, we have $\alpha a \le \left(h_*/(1 + \|q_0\|_{L^{\infty}}^2)\right)^{1/\beta}$, that is, 
\be 
(\alpha a)^{\beta} \le \frac{h_*}{1 + \|q_0\|_{L^{\infty}}^2}.
\ee 
Consequently, the right-hand side of \eqref{Hcoefficient} is at most $C h_*$. We choose $h_* = \min\left\{\frac{1}{2}, \frac{\varepsilon_0}{C}\right\}$, where $C$ is the constant in \eqref{Hcoefficient} and $\varepsilon_0$ is the constant in Proposition \ref{firstcontactprop}; it is independent of $q_0$, $\ell$, $a$, and $\beta$. Then \eqref{smallcoefficient} holds with $\omega = \omega_H$ for all $t \in [0, T_*)$ and $\rho \in (0, \ell)$, and Proposition \ref{firstcontactprop}, together with Step 1, yields \eqref{holderpreserved}. We emphasize that Theorem \ref{logtheorem} holds on the whole interval $[0, T_*)$ independently of the present argument, so that \eqref{Hcoefficient} is available at every time.

\smallskip\noindent
{\bf{Step 4.}} We prove \eqref{holderseminorm}. Since $\sqrt{2}\pi > 1$, we have $\alpha \log(1/\ell) < \alpha a \le \frac{1}{4}$, and hence 
\be \label{ellalpha}
\ell^{-\alpha} = \exp\left(\alpha \log \frac{1}{\ell}\right) \le e^{\frac{1}{4}} \le e.
\ee 
Let $t \in [0, T_*)$, $x \in \TT^2$, and $h \in [-\pi, \pi]^2 \setminus \left\{0\right\}$. If $|h| \le \ell$, then \eqref{holderpreserved} and \eqref{ellalpha} give 
\be 
\frac{|\delta_h q(x, t)|}{|h|^{\alpha}} \le 4\|q_0\|_{L^{\infty}} \ell^{-\alpha} \le 4e \|q_0\|_{L^{\infty}}.
\ee 
If $|h| > \ell$, then the maximum principle \eqref{eq:max-principle} and \eqref{ellalpha} give 
\be 
\frac{|\delta_h q(x, t)|}{|h|^{\alpha}} \le \frac{2\|q_0\|_{L^{\infty}}}{\ell^{\alpha}} \le 2e \|q_0\|_{L^{\infty}}.
\ee 
Taking the supremum over $x$, $h$, and $t$ in view of the definition \eqref{eq:holder-seminorm} yields \eqref{holderseminorm}. Finally, $\alpha$ depends only on $a$ and $\beta$, which depend only on $\|q_0\|_{L^{\infty}}$ and $\|\nabla q_0\|_{L^{\infty}}$ (the number $\ell_{\dagger}$ being fixed). This completes the proof of Theorem \ref{holdertheorem}.
\end{proof}
\begin{corollary}[Exponential decay] \label{cor:exponential-holder}
Assume the hypotheses of Theorem \ref{holdertheorem}. Let $Q = \|q_0\|_{L^{\infty}}$ and let $\alpha_0$ be the exponent given there. For $\alpha = \alpha_0/2$, there is an absolute constant $C$ such that
\be \label{eq:decay-maximal}
\|q(t)\|_{L^{\infty}} \le CQe^{-t},
\qquad
[q(t)]_{C^{\alpha}} \le CQe^{-t/2},
\qquad 0 \le t < T_*.
\ee
This is the case $m=0$ of \eqref{eq:main-holder} with the exponent chosen above.
\end{corollary}

\begin{proof}
We first prove the estimate for the supremum norm. Since the velocity is divergence-free and the charge has mean zero, the energy identity and the periodic Poincar\'e inequality give
\be \label{eq:decay-energy}
\frac{1}{2}\frac{d}{dt}\|q(t)\|_{L^2}^2
+ \|\Lambda^{1/2}q(t)\|_{L^2}^2 = 0,
\qquad
\|\Lambda^{1/2}q(t)\|_{L^2}^2 \ge \|q(t)\|_{L^2}^2.
\ee
The constant in the Poincar\'e inequality is $1$ on the torus of period $2\pi$. We therefore obtain
\be \label{eq:decay-Ltwo}
\|q(t)\|_{L^2} \le e^{-(t-s)}\|q(s)\|_{L^2}, \qquad 0 \le s \le t < T_*.
\ee

We next estimate the dissipation at a maximum point. Let $f$ be a nonzero real-valued smooth zero-mean function. Replacing $f$ by $-f$ if necessary, we choose $x_*$ so that $f(x_*) = \|f\|_{L^{\infty}}$. The integrand in \eqref{eq:K-kernel} is nonnegative at $x_*$. For $0 < r \le 1$, the kernel lower bound and Cauchy--Schwarz give
\be \label{eq:decay-maximum-ball}
\begin{aligned}
\Lambda f(x_*)
&\ge \frac{c_*}{r^3}\int_{|z| \le r}\bigl(\|f\|_{L^{\infty}}-f(x_*-z)\bigr)\,dz\\
&\ge \frac{c_*}{r^3}\left(\pi r^2 \|f\|_{L^{\infty}}-\sqrt{\pi}\,r\|f\|_{L^2}\right).
\end{aligned}
\ee
Assume first that $\|f\|_{L^{\infty}} \ge 2\|f\|_{L^2}/\sqrt{\pi}$. Taking $r = 2\|f\|_{L^2}/(\sqrt{\pi}\|f\|_{L^{\infty}}) \le 1$, we obtain $\Lambda f(x_*) \ge c\|f\|_{L^{\infty}}^2/\|f\|_{L^2}$. Otherwise, \eqref{eq:K-kernel} gives $K(z) \ge \kappa := c_*(\sqrt{2}\pi)^{-3}$ on $Q_0 \setminus \{0\}$. Since the function has mean zero, we obtain
\be
\begin{aligned}
\Lambda f(x_*) &\ge \kappa\int_{Q_0}\bigl(\|f\|_{L^{\infty}}-f(x_*-z)\bigr)\,dz\\
&= \kappa|\TT^2|\|f\|_{L^{\infty}} \ge c\frac{\|f\|_{L^{\infty}}^2}{\|f\|_{L^2}}.
\end{aligned}
\ee
Thus $\Lambda f(x_*) \ge c\|f\|_{L^{\infty}}^2/\|f\|_{L^2}$ in both cases, where $c>0$ is an absolute constant.

The transport term vanishes at a maximum point. Choosing the sign as above and evaluating the equation at such a point, we obtain, whenever $\|q(t)\|_{L^2}>0$,
\be
\frac{d^+}{dt}\|q(t)\|_{L^{\infty}} \le -c\frac{\|q(t)\|_{L^{\infty}}^2}{\|q(t)\|_{L^2}},
\ee
where $d^+/dt$ denotes the upper right Dini derivative. If $\|q(s)\|_{L^2}=0$, the solution remains zero for all later times. Otherwise, we use $\|q(t)\|_{L^2}\le \|q(s)\|_{L^2}$ for $t\ge s$ and integrate to get
\begin{equation*}
	\|q(t)\|_{L^{\infty}}
	\le \left(\|q(s)\|_{L^{\infty}}^{-1}+\frac{c(t-s)}{\|q(s)\|_{L^2}}\right)^{-1}\le \frac{\|q(s)\|_{L^2}}{c(t-s)}, \qquad s<t<T_*.
\end{equation*}
For $t\ge1$, we take $s=t-1$ in this bound and use \eqref{eq:decay-Ltwo} to obtain
\begin{equation*}
	\|q(t)\|_{L^{\infty}} \le c^{-1}\|q(t-1)\|_{L^2}\le c^{-1}e^{1-t}\|q_0\|_{L^2}
	\le 2\pi c^{-1}e^{1-t}Q.
\end{equation*}
For $0\le t\le1$, the maximum principle gives $\|q(t)\|_{L^{\infty}}\le Q\le eQe^{-t}$. These two bounds prove the first estimate in \eqref{eq:decay-maximal}. The second estimate follows from \eqref{holderseminorm} and interpolation. 
\end{proof}

\begin{proof}[Proof of Theorem \ref{thm:main}]
The case $q_0=0$ is immediate. Let $q_0^\varepsilon=\rho_\varepsilon*q_0$, with $\rho_\varepsilon$ a nonnegative smooth periodic mollifier, and let $q^\varepsilon$ be the corresponding maximal smooth solution. Then
\begin{equation*}
\begin{gathered}
\int_{\TT^2}q_0^\varepsilon=0,
\qquad \|q_0^\varepsilon\|_{L^\infty}\le Q,
\\
\qquad \|\nabla q_0^\varepsilon\|_{L^\infty}\le\|\nabla q_0\|_{L^\infty},
\qquad q_0^\varepsilon\to q_0\quad\text{in }C^1.
\end{gathered}
\end{equation*}
The modulus arguments in Theorems \ref{logtheorem} and \ref{holdertheorem} use these norms only through upper bounds. Use the common bounds above in \eqref{params}, \eqref{betachoice}, and \eqref{alphachoice}, with modulus amplitude $4Q$. They give one exponent $2\sigma\in(0,\frac1{16})$ such that
\be \label{eq:main-uniform-holder-approximation}
\sup_\varepsilon\sup_{0\le t<T_*^\varepsilon}
[q^\varepsilon(t)]_{C^{2\sigma}}\le4eQ.
\ee
If $T_*^\varepsilon<\infty$, apply Lemma \ref{lem:electroconvection-smoothing} on $[0,T]$, with $\alpha_0=\sigma$ and $m=3$, and let $T\uparrow T_*^\varepsilon$. This gives
\begin{equation*}
\sup_{T_*^\varepsilon/2\le t<T_*^\varepsilon}
\|q^\varepsilon(t)\|_{H^3}<\infty,
\end{equation*}
contradicting \eqref{eq:blowup}. Thus every $q^\varepsilon$ is global. The appendix estimates and \eqref{eq:main} give, along a subsequence,
\begin{equation*}
q^\varepsilon\longrightarrow q
\quad\text{in }C^\infty_{\mathrm{loc}}(\TT^2\times(0,\infty)).
\end{equation*}
The limit solves \eqref{eq:main} and inherits \eqref{eq:main-Linfty} and \eqref{eq:main-uniform-holder-approximation}.

We verify the $C^1$ initial trace. Lemma \ref{lem:electroconvection-smoothing} and \eqref{eq:app-velocity-tame-smoothing} give, for $0<t\le T$,
\begin{equation*}
[q^\varepsilon(t)]_{C^{1+\sigma}}
+\|\nabla u^\varepsilon(t)\|_{L^\infty}
\le C_Tt^{\sigma-1}.
\end{equation*}
The differentiated equation and the maximum principle imply
\begin{equation*}
\|\nabla q^\varepsilon(t)\|_{L^\infty}
\le\|\nabla q_0\|_{L^\infty}\exp(C_Tt^\sigma).
\end{equation*}
For fixed $g_\delta=\rho_\delta*\nabla q_0$, set $w=\nabla q^\varepsilon-g_\delta$. Then
\begin{equation*}
(\pa_t+u^\varepsilon\cdot\nabla+\Lambda)w
=-(\nabla u^\varepsilon)^T\nabla q^\varepsilon
-u^\varepsilon\cdot\nabla g_\delta-\Lambda g_\delta,
\end{equation*}
and hence
\begin{equation*}
\|\nabla q^\varepsilon(t)-g_\delta\|_{L^\infty}
\le\|\nabla q_0^\varepsilon-g_\delta\|_{L^\infty}
+C_Tt^\sigma+C_{T,\delta}t.
\end{equation*}
Let $\varepsilon\downarrow0$, then $t\downarrow0$, and then $\delta\downarrow0$. This gives $\nabla q(t)\to\nabla q_0$ uniformly. The zero-mean condition also gives
\begin{equation*}
\|q(t)-q_0\|_{L^\infty}
\le C\|\nabla q(t)-\nabla q_0\|_{L^\infty}\longrightarrow0.
\end{equation*}
Thus $q\in C([0,\infty);C^1(\TT^2))$.

For two solutions in this class,
\begin{equation*}
\begin{aligned}
\|u_1-u_2\|_{L^2}
&\le C\bigl(\|Rq_1\|_{L^\infty}+\|q_2\|_{L^\infty}\bigr)
\|q_1-q_2\|_{L^2},\\
\frac{d}{dt}\|q_1-q_2\|_{L^2}^2
&\le C_T\|q_1-q_2\|_{L^2}^2.
\end{aligned}
\end{equation*}
Gronwall's inequality proves uniqueness.

Fix $\alpha\in(0,1/2)$. The bound above gives
\begin{equation*}
\sup_{0\le t\le1}[q(t)]_{C^\alpha}
\le C_\alpha\sup_{0\le t\le1}\|\nabla q(t)\|_{L^\infty}\le C_0.
\end{equation*}
For $m\ge1$, choose an integer $N$ such that $N(1-\alpha)>m$, and set
 $\theta=\frac{m+\alpha-1}{N+\sigma-1}\in(0,1).$
Interpolation between the gradient bound and Lemma \ref{lem:electroconvection-smoothing}, with $\alpha_0=\sigma$, gives, for $0<t\le1$,
\begin{equation*}
\begin{aligned}
t^m[q(t)]_{C^{m+\alpha}}
&\le C_{m,\alpha,\sigma}t^m
\|\nabla q(t)\|_{L^\infty}^{1-\theta}
[q(t)]_{C^{N+\sigma}}^\theta\le C_mt^{m-(N-\sigma)\theta},\\
m-(N-\sigma)\theta
&=\frac{N(1-\alpha)-m+\sigma(2m+\alpha-1)}{N+\sigma-1}>0.
\end{aligned}
\end{equation*}
This proves \eqref{eq:main-holder} for $0\le t\le1$, including the zero extension for $m\ge1$.

For $t\ge1$ and $m\ge0$, apply the same lemma on $[t-1,t]$ at order $3m+3$:
\begin{equation*}
\sup_{t\ge1}[q(t)]_{C^{3m+3+\sigma}}\le C_m.
\end{equation*}
The first estimate in \eqref{eq:decay-maximal} passes from $q^\varepsilon$ to $q$. With $\theta_m=(m+\alpha)/(3m+3+\sigma)<1/3$, interpolation yields
\begin{equation*}
\begin{aligned}
[q(t)]_{C^{m+\alpha}}
&\le C_{m,\alpha,\sigma}\|q(t)\|_{L^\infty}^{1-\theta_m}
[q(t)]_{C^{3m+3+\sigma}}^{\theta_m}\le C_me^{-2t/3}.
\end{aligned}
\end{equation*}
Finally, $\sup_{t\ge1}t^me^{-t/6}<\infty$. This proves \eqref{eq:main-holder} for every fixed $\alpha\in(0,1)$.
\end{proof}

\appendix
\section{A time-weighted H\"older estimate}
\label{app:weighted-holder}

We use the freezing argument of \cite[Proposition 8]{CIN} on $\TT^2$. Periodic functions are identified with their extensions to $\RR^2$.

\begin{lemma}\label{lem:weighted-holder}
Let $0<\alpha_0<1/2$ and $T>0$. Let $b$, $v$, and $f$ be smooth periodic functions on $[0,T]\times\TT^2$, where $b$ is vector-valued and $v$ and $f$ are real-valued. Suppose that
\be \label{eq:app-linear-equation}
\pa_t v+b\cdot\nabla v+\Lambda v=f,
\qquad v(0)=v_0.
\ee
Then
\be \label{z37}
\begin{aligned}
\sup_{0\le t\le T}[v(t)]_{C^{2\alpha_0}}
+\sup_{0<t\le T}t^{1-\alpha_0}[v(t)]_{C^{1+\alpha_0}}&\le C_{\alpha_0}\left(\|v_0\|_{C^{2\alpha_0}}
+\sup_{0<s\le T}s^{1-\alpha_0}\|f(s)\|_{C^{\alpha_0}}\right)\\
&\qquad+C_{\alpha_0}\|b\|_{L^\infty(0,T;C^{\alpha_0})}^{2/\alpha_0}
T^{2(1-\alpha_0)}\|v\|_{L^\infty(0,T;L^\infty)}.
\end{aligned}
\ee
\end{lemma}

\begin{proof}
The Poisson kernel satisfies
\begin{equation*}
\begin{gathered}
P_\tau(y)=c_2\frac{\tau}{(\tau^2+|y|^2)^{3/2}},
\qquad \int_{\RR^2}P_\tau=1,\\
|\nabla^jP_\tau(y)|\le C_j\tau(\tau+|y|)^{-3-j},\qquad j=0,1,2.
\end{gathered}
\end{equation*}
Hence, for $0<\beta<1$,
\be \label{eq:app-poisson-moments}
\begin{aligned}
\int_{\RR^2}|\nabla P_\tau(y)|\,|y|^\beta\,dy
&\le C_\beta\tau^{\beta-1},\\
\int_{\RR^2}|\delta_h\nabla P_\tau(y)|\,|y|^\beta\,dy
&\le C_\beta |h|\tau^{\beta-2}\quad (|h|\le\tau),\\
\int_{\RR^2}|\delta_h^2P_\tau(y)|\,|y|^\beta\,dy
&\le C_\beta |h|^\beta\min\{|h|/\tau,1\}^{2-\beta}.
\end{aligned}
\ee
For an even mollifier $\eta_\varepsilon$,
\begin{equation*}
\begin{aligned}
\|g-\eta_\varepsilon*g\|_{L^\infty}
+\varepsilon^2\|\nabla^2(\eta_\varepsilon*g)\|_{L^\infty}
&\le C_{\alpha_0}[g]_{C^{2\alpha_0}}\varepsilon^{2\alpha_0}.
\end{aligned}
\end{equation*}
This implies 
\begin{align*}
	\|\delta_h\delta_zg\|_{L^\infty}\le C_{\alpha_0}[g]_{C^{2\alpha_0}}
	\left(\varepsilon^{2\alpha_0}+|h||z|\varepsilon^{2\alpha_0-2}\right).
\end{align*}
Taking $\varepsilon=\sqrt{|h||z|}$ gives
\be \label{eq:app-mixed-increment}
\|\delta_h\delta_z g\|_{L^\infty}
\le C_{\alpha_0}[g]_{C^{2\alpha_0}}|h|^{\alpha_0}|z|^{\alpha_0}.
\ee
Using $\int\nabla P_t=0$, we obtain
\be \label{eq:app-initial-gradient}
\begin{aligned}
\delta_h\nabla(P_t*g)(x)
&=\int_{\RR^2}\nabla P_t(y)
\bigl(\delta_hg(x-y)-\delta_hg(x)\bigr)\,dy,\\
\|\delta_h\nabla(P_t*g)\|_{L^\infty}
&\le C_{\alpha_0}[g]_{C^{2\alpha_0}}|h|^{\alpha_0}t^{\alpha_0-1}.
\end{aligned}
\ee
H\"older interpolation gives
\be \label{eq:app-interpolation}
\begin{aligned}
[v(s)]_{C^{\alpha_0}}
&\le C_{\alpha_0}\|v(s)\|_{L^\infty}^{1/2}
[v(s)]_{C^{2\alpha_0}}^{1/2},\\
\|\nabla v(s)\|_{L^\infty}
&\le C_{\alpha_0}[v(s)]_{C^{\alpha_0}}^{\alpha_0}
[v(s)]_{C^{1+\alpha_0}}^{1-\alpha_0}.
\end{aligned}
\ee
Fix $(t,x)\in(0,T]\times\RR^2$ and solve
\begin{equation*}
\dot\xi(s)=b(\xi(s),s),\qquad \xi(t)=x,
\end{equation*}
and put $V(s,y)=v(\xi(s)+y,s)$. Then
\begin{equation*}
\begin{gathered}
\pa_s V+\Lambda V=f(\xi(s)+y,s)+R_s(y),\\
R_s(y)=(b(\xi(s),s)-b(\xi(s)+y,s))\cdot\nabla v(\xi(s)+y,s).
\end{gathered}
\end{equation*}
Thus
\be \label{eq:app-frozen-duhamel}
\begin{aligned}
V(t,y)=P_t*V(0,\cdot)(y)+\int_0^tP_{t-s}*\bigl(f(\xi(s)+\cdot,s)+R_s\bigr)(y)\,ds.
\end{aligned}
\ee
We differentiate in $y$ with the trajectory $\xi$ fixed. Since $\xi(t)=x$, we have $V(t,y)=v(x+y,t)$.

The bound
\begin{equation*}
|R_s(y)|\le\|b\|_{L^\infty(0,T;C^{\alpha_0})}
|y|^{\alpha_0}\|\nabla v(s)\|_{L^\infty},
\end{equation*}
together with \eqref{eq:app-poisson-moments} and the cancellation $\int\delta_h^2P_\tau=0$, gives
\be \label{eq:app-second-difference}
\begin{aligned}
|\delta_h^2v(x,t)|
&\le[v_0]_{C^{2\alpha_0}}|h|^{2\alpha_0}
+C_{\alpha_0}\int_0^t |h|^{\alpha_0}\min\{|h|/(t-s),1\}^{2-\alpha_0}\left(\|f\|_{C^{\alpha_0}}
+\|b\|_{L^\infty(0,T;C^{\alpha_0})}\|\nabla v\|_{L^\infty}\right)(s)ds
\end{aligned}
\ee
This implies 
\be \label{eq:app-lower-holder-bound}
\begin{aligned}
	&\sup_{0\le t\le T}[v(t)]_{C^{2\alpha_0}}\le C_{\alpha_0}\left([v_0]_{C^{2\alpha_0}}
	+\sup_{0<s\le T}s^{1-\alpha_0}\|f(s)\|_{C^{\alpha_0}}\right)+C_{\alpha_0}\|b\|_{L^\infty(0,T;C^{\alpha_0})}
	\sup_{0<s\le T}s^{1-\alpha_0}\|\nabla v(s)\|_{L^\infty}.
\end{aligned}
\ee
To estimate the difference of the gradients, write $\tau=t-s$ and split the time integral at $\tau=|h|$. For $0<\tau<|h|$, we use
\begin{equation*}
|\delta_h f(\xi(s)+y,s)-\delta_h f(\xi(s),s)|
\le C\|f(s)\|_{C^{\alpha_0}}|h|^{\alpha_0/2}|y|^{\alpha_0/2}.
\end{equation*}
Also,
\begin{equation*}
\begin{aligned}
R_s(y)
&=(b(\xi(s)+h,s)-b(\xi(s)+y,s))\cdot\nabla v(\xi(s)+y,s)\\
&\quad+(b(\xi(s),s)-b(\xi(s)+h,s))\cdot\nabla v(\xi(s)+y,s).
\end{aligned}
\end{equation*}
Since $\int\nabla P_\tau=0$, for $\tau<|h|$,
\begin{equation*}
\begin{aligned}
|\delta_h(\nabla P_\tau*R_s)(0)|
&\le C_{\alpha_0}\|b\|_{L^\infty(0,T;C^{\alpha_0})}\tau^{\alpha_0-1}\left(\|\nabla v(s)\|_{L^\infty}
+|h|^{\alpha_0}[v(s)]_{C^{1+\alpha_0}}\right),\quad \tau^{\alpha_0-1}\le |h|^{\alpha_0/2}\tau^{\alpha_0/2-1}.
\end{aligned}
\end{equation*}
Together with \eqref{eq:app-initial-gradient}, this gives
\be \label{eq:app-gradient-difference}
\begin{aligned}
|\delta_h\nabla v(x,t)|
&\le C_{\alpha_0}[v_0]_{C^{2\alpha_0}}|h|^{\alpha_0}t^{\alpha_0-1}
+C_{\alpha_0}\int_0^t k_1(|h|,t-s)\left(\|f(s)\|_{C^{\alpha_0}}
+\|b\|_{L^\infty(0,T;C^{\alpha_0})}\|\nabla v(s)\|_{L^\infty}\right)\,ds\\
&\quad+C_{\alpha_0}\|b\|_{L^\infty(0,T;C^{\alpha_0})}|h|^{\alpha_0}
\int_{\substack{0<s<t\\t-s<|h|}}(t-s)^{\alpha_0-1}[v(s)]_{C^{1+\alpha_0}}\,ds,\\
k_1(|h|,\tau)&=|h|^{\alpha_0/2}\tau^{\alpha_0/2-1}
\min\{|h|/\tau,1\}^{1-\alpha_0/2}.
\end{aligned}
\ee
This implies
\be \label{eq:app-small-increment}
\begin{aligned}
t^{1-\alpha_0}\frac{|\delta_h\nabla v(x,t)|}{|h|^{\alpha_0}}&\le C_{\alpha_0}\left([v_0]_{C^{2\alpha_0}}
+\sup_{0<s\le T}s^{1-\alpha_0}\|f(s)\|_{C^{\alpha_0}}\right)+C_{\alpha_0}\|b\|_{L^\infty(0,T;C^{\alpha_0})}
\sup_{0<s\le T}s^{1-\alpha_0}\|\nabla v(s)\|_{L^\infty}\\
&\qquad+C_{\alpha_0}\|b\|_{L^\infty(0,T;C^{\alpha_0})}|h|^{\alpha_0}
\sup_{0<s\le T}s^{1-\alpha_0}[v(s)]_{C^{1+\alpha_0}}.
\end{aligned}
\ee
If $b$ is not identically zero, choose $
\rho=\left(4C_{\alpha_0}\|b\|_{L^\infty(0,T;C^{\alpha_0})}\right)^{-1/\alpha_0}.$\\
For $|h|\le\rho$, the last term in \eqref{eq:app-small-increment} is bounded by
$\frac14\sup_{0<s\le T}s^{1-\alpha_0}[v(s)]_{C^{1+\alpha_0}}.$\\
For $|h|>\rho$,
\begin{equation*}
t^{1-\alpha_0}\frac{|\delta_h\nabla v(x,t)|}{|h|^{\alpha_0}}
\le2\rho^{-\alpha_0}t^{1-\alpha_0}\|\nabla v(t)\|_{L^\infty}\le C_{\alpha_0}\|b\|_{L^\infty(0,T;C^{\alpha_0})}
\sup_{0<s\le T}s^{1-\alpha_0}\|\nabla v(s)\|_{L^\infty}.
\end{equation*}
Taking suprema and absorbing this term gives
\be \label{eq:app-gradient-holder-bound}
\begin{aligned}
\sup_{0<t\le T}t^{1-\alpha_0}[v(t)]_{C^{1+\alpha_0}}&\le C_{\alpha_0}\left([v_0]_{C^{2\alpha_0}}
+\sup_{0<s\le T}s^{1-\alpha_0}\|f(s)\|_{C^{\alpha_0}}\right)\\
&\qquad+C_{\alpha_0}\|b\|_{L^\infty(0,T;C^{\alpha_0})}
\sup_{0<s\le T}s^{1-\alpha_0}\|\nabla v(s)\|_{L^\infty}.
\end{aligned}
\ee
For $b=0$, use \eqref{eq:app-small-increment} directly.\\
Finally, \eqref{eq:app-interpolation} gives
\be \label{eq:app-weighted-source}
\begin{aligned}
&\sup_{0<s\le T}s^{1-\alpha_0}\|\nabla v(s)\|_{L^\infty}\le C_{\alpha_0}T^{\alpha_0(1-\alpha_0)}
\left(\sup_{0\le s\le T}[v(s)]_{C^{\alpha_0}}\right)^{\alpha_0}
\left(\sup_{0<s\le T}s^{1-\alpha_0}[v(s)]_{C^{1+\alpha_0}}\right)^{1-\alpha_0}\\
&\quad\le C_{\alpha_0}T^{\alpha_0(1-\alpha_0)}
\|v\|_{L^\infty(0,T;L^\infty)}^{\alpha_0/2}\left(\sup_{0\le s\le T}[v(s)]_{C^{2\alpha_0}}
+\sup_{0<s\le T}s^{1-\alpha_0}[v(s)]_{C^{1+\alpha_0}}\right)^{1-\alpha_0/2}.
\end{aligned}
\ee
Combining \eqref{eq:app-lower-holder-bound}, \eqref{eq:app-gradient-holder-bound}, and \eqref{eq:app-weighted-source}, and applying Young's inequality with exponents $2/(2-\alpha_0)$ and $2/\alpha_0$, we obtain \eqref{z37}.
\end{proof}

\begin{lemma}[Homogeneous H\"older smoothing]\label{lem:electroconvection-smoothing}
Let $0<\alpha_0<1/2$ and $T>0$. Let $q$ be a real-valued, zero-mean periodic solution of \eqref{eq:main}, with initial condition $q_0$, that is smooth for positive times. Suppose that
\begin{equation*}
\sup_{0\le t\le T}[q(t)]_{C^{2\alpha_0}}<\infty.
\end{equation*}
Then, for every integer $m\ge1$,
\be \label{eq:app-electroconvection-smoothing}
\begin{aligned}
\sup_{0<t\le T}t^{m-\alpha_0}[q(t)]_{C^{m+\alpha_0}}&\le C_{m,\alpha_0}(1+T)^{(2-\alpha_0)m-\alpha_0}
\left(\sup_{0\le t\le T}[q(t)]_{C^{2\alpha_0}}\right)\\
&\qquad\quad\times\left(1+\|q_0\|_{L^\infty}
+\sup_{0\le t\le T}[q(t)]_{C^{2\alpha_0}}\right)^{(2+4/\alpha_0)m-2}.
\end{aligned}
\ee
The constant $C_{m,\alpha_0}$ depends only on $m$, $\alpha_0$, and the fixed torus.
\end{lemma}

\begin{proof}
First assume that $q$ is smooth up to $t=0$. The zero-mean condition gives
\be \label{eq:app-homogeneous-poincare}
\begin{aligned}
\|q(t)\|_{L^\infty}&\le C_{\alpha_0}[q(t)]_{C^{2\alpha_0}},\\
\|\partial^\nu q(t)\|_{C^{\alpha_0}}
&\le C_{|\nu|,\alpha_0}[q(t)]_{C^{|\nu|+\alpha_0}}
\qquad (|\nu|\ge1).
\end{aligned}
\ee

The maximum principle and H\"older interpolation give
\begin{equation*}
\sup_{0\le t\le T}[q(t)]_{C^{\alpha_0}}
\le C_{\alpha_0}\left(\|q_0\|_{L^\infty}
+\sup_{0\le t\le T}[q(t)]_{C^{2\alpha_0}}\right).
\end{equation*}
The H\"older bounds for $R$ and $\PP$ imply
\be \label{eq:app-velocity-holder-smoothing}
\|u\|_{L^\infty(0,T;C^{\alpha_0})}
\le C_{\alpha_0}\left(\|q_0\|_{L^\infty}
+\sup_{0\le t\le T}[q(t)]_{C^{2\alpha_0}}\right)^2.
\ee
Leibniz's rule and H\"older interpolation give, for $|\nu|\ge1$,
\be \label{eq:app-velocity-tame-smoothing}
\begin{aligned}
\|\partial^\nu u(t)\|_{C^{\alpha_0}}
\le C_{|\nu|,\alpha_0}[q(t)]_{C^{\alpha_0}}
[q(t)]_{C^{|\nu|+\alpha_0}}.
\end{aligned}
\ee

For $m=1$, apply \eqref{z37} with $b=u$ and $f=0$, and use \eqref{eq:app-homogeneous-poincare} and \eqref{eq:app-velocity-holder-smoothing}.

Let $m\ge2$ and assume that the estimate holds for orders $1,\ldots,m-1$. For $|\beta|=m-1$, set $v_\beta=t^{m-1}\partial^\beta q$. Then $v_\beta(0)=0$ and
\be \label{eq:app-weighted-differentiated-charge}
\begin{aligned}
\pa_t v_\beta+u\cdot\nabla v_\beta+\Lambda v_\beta
&=(m-1)t^{m-2}\partial^\beta q-t^{m-1}\sum_{0<\nu\le\beta}\binom\beta\nu
\partial^\nu u\cdot\nabla\partial^{\beta-\nu}q
=:f_\beta.
\end{aligned}
\ee
By \eqref{eq:app-velocity-tame-smoothing} and the algebra property of $C^{\alpha_0}$,
\be \label{eq:app-charge-commutator-smoothing}
\begin{aligned}
\left\|\sum_{0<\nu\le\beta}\binom\beta\nu
\partial^\nu u\cdot\nabla\partial^{\beta-\nu}q\right\|_{C^{\alpha_0}}\le C_{m,\alpha_0}[q]_{C^{\alpha_0}}
\sum_{j=1}^{m-1}[q]_{C^{j+\alpha_0}}[q]_{C^{m-j+\alpha_0}}.
\end{aligned}
\ee
The time weights satisfy
\begin{equation*}
t^{m-\alpha_0}t^{-(j-\alpha_0)}t^{-(m-j-\alpha_0)}=t^{\alpha_0}.
\end{equation*}
Moreover,
\begin{equation*}
\begin{aligned}
&\sup_{0<t\le T}t^{1-\alpha_0}
\|(m-1)t^{m-2}\partial^\beta q(t)\|_{C^{\alpha_0}}\le C_{m,\alpha_0}\sup_{0<t\le T}t^{m-1-\alpha_0}
[q(t)]_{C^{m-1+\alpha_0}},\\
&\|v_\beta\|_{L^\infty(0,T;L^\infty)}
\le C_{m,\alpha_0}T^{\alpha_0}\sup_{0<t\le T}t^{m-1-\alpha_0}
[q(t)]_{C^{m-1+\alpha_0}}.
\end{aligned}
\end{equation*}
Applying \eqref{z37} to each $v_\beta$ and summing over $|\beta|=m-1$, we obtain
\be \label{eq:app-smoothing-recursion}
\begin{aligned}
&\sup_{0<t\le T}t^{m-\alpha_0}[q(t)]_{C^{m+\alpha_0}}\le C_{m,\alpha_0}\left[1+T^{2-\alpha_0}
\left(1+\|q_0\|_{L^\infty}
+\sup_{0\le s\le T}[q(s)]_{C^{2\alpha_0}}\right)^{4/\alpha_0}\right]\sup_{0<t\le T}t^{m-1-\alpha_0}
[q(t)]_{C^{m-1+\alpha_0}}\\
&\qquad+C_{m,\alpha_0}T^{\alpha_0}
\left(1+\|q_0\|_{L^\infty}
+\sup_{0\le s\le T}[q(s)]_{C^{2\alpha_0}}\right)\sum_{j=1}^{m-1}
\left(\sup_{0<t\le T}t^{j-\alpha_0}[q(t)]_{C^{j+\alpha_0}}\right)
\left(\sup_{0<t\le T}t^{m-j-\alpha_0}[q(t)]_{C^{m-j+\alpha_0}}\right).
\end{aligned}
\ee
Substituting the induction hypotheses into \eqref{eq:app-smoothing-recursion} gives \eqref{eq:app-electroconvection-smoothing}. 

For solutions that are smooth only for positive times, repeat the argument on $[\varepsilon,T]$ with
\begin{equation*}
\begin{gathered}
v_\beta(t)=(t-\varepsilon)^{m-1}\partial^\beta q(t),
\qquad v_\beta(\varepsilon)=0\quad(m\ge2),\\
\|q(\varepsilon)\|_{C^{2\alpha_0}}
\le C_{\alpha_0}\sup_{0\le s\le T}[q(s)]_{C^{2\alpha_0}},
\qquad \|q(\varepsilon)\|_{L^\infty}\le\|q_0\|_{L^\infty}.
\end{gathered}
\end{equation*}
The constants are independent of $\varepsilon$. Letting $\varepsilon\downarrow0$ completes the proof.
\end{proof}

\vspace{.3cm}

{\bf{Declarations}}  

\noindent The authors have no conflicts of interest. 

\noindent There are no data associated with this work.

\vspace{0.3cm}

{\bf{Acknowledgments.}} E.A. was partially supported by the University Research Board (URB) of the American University of Beirut under Grant No. 104752. P.C. was partially supported by NSF grant DMS-2606072. M.I. was partially supported by
NSF grant DMS-2204614. Q.L.~was partially supported by the Simons grant SFI-MPS-TSM-00013384. Q.-H.N. was supported by the CAS Project for Young Scientists in Basic Research (Grant No. YSBR-031) and by the NSFC Research Fund for International Excellent Young Scientists (Grant No. 1251101538).



\vspace{0.3cm}

{\bf Disclaimer of AI use.} Generative artificial intelligence tools (GPT 6 Astra, and Claude Opus 5.5 and Fable 5.1) have been used in the preparation of the manuscript. The authors interacted with AI tools, gave prompts and suggestions to generate a rough first draft with some main ideas, which were then independently verified by the authors. Then the authors rewrote the whole paper, including the structure of the paper, the way of presenting results, the proofs of all theorems, and checked carefully the arguments. The authors take full responsibility for the manuscript as it is presently written.

\end{document}